\documentclass{amsart}
\usepackage{mathabx}
\usepackage{amsmath}
\usepackage{amssymb}
\usepackage{mathrsfs} 
\usepackage{enumitem}
\usepackage{amscd}
\usepackage{epsfig}
\usepackage{accents}
\usepackage{scalerel,stackengine}
\usepackage{xcolor}
\usepackage{extarrows}
\usepackage{enumitem}
\usepackage{bm}
\usepackage{main}

\stackMath

\usepackage[
backend=biber, 
hyperref=true, 
style=ext-numeric,
citexref=true,
url=false,
doi=false,
isbn=false,
eprint=true,
articlein=false,
giveninits=true,
date=year,
maxnames=5,
minnames=5,
maxalphanames=5,
minalphanames=5
]{biblatex}  
\usepackage{hyperref}
\hypersetup{
	colorlinks=true,
	allcolors=blue
}

\DeclareFieldFormat[online]{date}{Last Modified: #1}  % Add "last modified" before date in online items
\DeclareFieldFormat[article]{pages}{#1}  % Do not include pp for articles
\DeclareFieldFormat
[article,inbook,incollection,inproceedings,patent,thesis,unpublished]
{title}{#1}  % Remove quotes from article titles
\DeclareFieldFormat
[article,inbook,incollection,inproceedings,patent,thesis,unpublished]
{titlecase:title}{\MakeSentenceCase*{#1}} %%% Make article titles in sentence case
\DeclareFieldFormat[article,periodical]{number}{\mkbibparens{#1}}
\DeclareFieldFormat{issuedate}{#1}
\allowdisplaybreaks
\numberwithin{equation}{section}
\newtheorem{theorem}{Theorem}[section]
\newtheorem*{theorem*}{Theorem}
\newtheorem{lemma}[theorem]{Lemma}
\newtheorem{proposition}[theorem]{Proposition}
\newtheorem{corollary}[theorem]{Corollary}
\newtheorem*{corollary*}{Corollary}

\theoremstyle{definition}

\newtheorem{definition}[theorem]{Definition}

\newtheorem{remark}[theorem]{Remark}

\begin{document}
\title{Measures with (nearly) Rajchman Fourier transform}

\author{Emily R. Korfanty}
\address{Department of Mathematical and Statistical Sciences, University of Alberta, Edmonton, AB,  T6G 2G1, Canada \\
}
\email{ekorfant@ualberta.ca}
\urladdr{}



% \author{Nicolae Strungaru}
% \address{Department of Mathematical Sciences, MacEwan University \\
% 10700 -- 104 Avenue, Edmonton, AB, T5J 4S2, Canada\\
% and \\
% Institute of Mathematics ``Simon Stoilow''\\
% Bucharest, Romania}
% \email{strungarun@macewan.ca}
% \urladdr{https://sites.google.com/macewan.ca/nicolae-strungaru/home}

\begin{abstract} In this paper we generalize the theory of Rajchman measures to the setting of infinite measures on locally compact abelian groups.  We then study measures whose Fourier transform is a Rajchman measure or the sum of a Rajchman measure and a Dirac measure at the origin, giving several characterizations of this property.  Moreover, we show that every rotationally invariant and radially concentrated measure is nearly Rajchman.
\end{abstract}

\maketitle
\section{Introduction}  

Following the discovery of quasicrystals \cite{SBGC1984}, mathematical diffraction theory was developed to explore the phenomenon of Bragg peaks appearing in the diffraction from nonperiodic structures.  Hof introduced a rigorous framework for studying this type of diffraction \cite{Hof1995}, in which the diffraction is defined as the Fourier transform of a translation-bounded measure called the autocorrelation, which is constructed via a reflected Eberlein convolution \cite{LSS2024b} of the underlying structure.

Delone sets arising from nonperiodic tilings and cut-and-project schemes are important structures of interest in diffraction; see \cite{BG2013} for an overview.  For regular model sets, the diffraction is known to be pure point and can be described explicitly \cite{Sch2000}. More broadly, it is known that the diffraction is pure point if and only if the underlying measure is mean almost periodic \cite{LSS2020}.

Much less is understood for systems without pure point diffraction.  This is especially true for tilings with statistical circular symmetry, whose diffraction is necessarily rotationally invariant \cite{Fre2008}.  Of these, the pinwheel tiling is the most explored \cite{BFG2007,BFG2007a,GD2011,MPS2006}, yet it remains unknown whether its diffraction consists of circles or if it has a radially diffuse component.  The primary motivation for this paper is to offer a new perspective on the radial spectral type of rotationally invariant diffraction by extending the theory of Rajchman measures.  

The term \emph{Rajchman measure} refers to a finite measure $\mu$ such that the Fourier transform $\hmu$ is continuous and vanishing at infinity. 
To the author's knowledge, the Rajchman property has not yet been explored for the class of infinite complex Radon measures considered in diffraction theory.   This paper aims to fill that gap with a systematic treatment of infinite Rajchman measures on locally compact abelian groups.

Rajchman measures received their name due to early work by Rajchman and his student, who focused on Borel measures on the circle. Subsequent work focused on characterizing the set of Rajchman measures by collections of common null sets; see the survey paper \cite{Lyo1995} and the references therein. There is also a large body of work dedicated to the study of the rate of decay of the Fourier transform of (finite) measures arising from iterated function systems; see \cite{Sah2025} for an overview.

It follows from the Riemann--Lebesgue lemma that any finite absolutely continuous measure is a Rajchman measure. Building on this idea, Rajchman and his student proved that any finite measure that is absolutely continuous with respect to a Rajchman measure is Rajchman \cite{Lyo1995,MG1928,Raj1928,Raj1929}.  

It was noted in \cite{Lyo1985} that this property also holds in the general setting of finite Rajchman measures on locally compact abelian groups, citing as evidence  the density of trigonometric polynomials in the space of integrable functions \cite[Lem.~31.4]{HR1970}.  For completeness, we provide the proof in Theorem~\ref{thm:ac}.  We show in Corollary~\ref{cor:ac-infinite} and Corollary~\ref{cor:RLL-infinite} that our generalized space of Rajchman measures remains closed under absolute continuity, and that the Riemann--Lebesgue lemma still holds.

Let $G$ be a locally compact abelian group and let $\Cc(G)$ be the space of continuous and compactly supported functions on $G$.  We extend the definition of the Rajchman property beyond finite measures in the natural way by defining an infinite measure to be Rajchman if its product with any test function is Rajchman. 

We also introduce the notion of a \emph{nearly Rajchman measure}, which is any measure of the form $c \delta_0 + \nu$, where $\nu$ is a Rajchman measure, $c \in \CC$, and $\delta_0$ is the Dirac measure at $0$.    This addresses the Bragg peak at the origin that is always present in the diffraction from a Delone set with nonzero density; see \cite[Cor.~7.5]{LS2026}.   

In the Euclidean setting, we are interested in radial spectral types of rotationally invariant measures in dimensions $d \geq 2$.  We prove the following: if a measure $\mu$ on~$\RR^d$ is rotationally invariant and radially concentrated, then $\mu$ is nearly Rajchman; see Proposition~\ref{prop:Rajchman-Rd-1}; see Corollary~\ref{cor:sc}.  Here, by radially concentrated, we mean that $\mu$ is concentrated on a countable union of spheres centered at the origin; this terminology was recently introduced in \cite{KM2025}; see Definition~\ref{def:radially-concentrated}.  

This has a notable consequence. Let $\mu$ be a rotationally invariant and radially concentrated measure.  If $\nu$ is absolutely continuous with respect to the Lebesgue measure, then $\mu + \nu$ is nearly Rajchman.  However, it is the contrapositive which has the most potential for applications when applied to diffraction measures:  
\begin{corollary}
    Let $\mu$ be a rotationally invariant measure on~$\RR^d$ for $d \geq 2$.  If $\mu$ is not nearly Rajchman, then $\mu$ must have a nontrivial, singular continuous component.  Moreover, the singular continuous component is not radially concentrated.
\end{corollary}

Therefore, by further characterizing the nearly Rajchman property, one produces further sufficient conditions for the existence of this radial feature in diffraction.

Our main results in this direction can be summarized in the following theorem; see Theorem~\ref{thm:ft-nr}, Corollary~\ref{cor:very-nice}, and Theorem~\ref{thm-diff-nr}.

\begin{theorem}
Let $G$ be second countable and noncompact, and let $\gamma$ be a positive, Fourier transformable and translation bounded measure on $G$. Then the following are equivalent:
\begin{enumerate}[label=(\roman*)]
        \item \label{itm:NRM} The measure $\hgamma$ is nearly Rajchman;
        \item \label{itm:integral} The limit $\lim_{x\rightarrow\infty}\gamma * \varphi (x)$ exists for all $\varphi \in \Cc(G)$;
        \item \label{itm:volume} The limit $\lim_{x\rightarrow \infty} \gamma(x + W)$ exists for all precompact Borel sets $W$ with almost no boundary, i.e., with $\vol(\partial W) = 0$,
\end{enumerate}
In this case, when \ref{itm:NRM}-\ref{itm:volume} hold, we have
\[
    \lim_{x\rightarrow\infty}\gamma * \varphi (x) = \hgamma(\{0\})\int_{G} \varphi(t)\,\dd t \ts ,
\]
for all $\varphi \in \Cc(G)$, and
\[
\lim_{x\rightarrow \infty} \gamma(x + W) = \hgamma(\{0\})\vol(W) \ts ,
\]
for all precompact Borel sets $W$ with almost no boundary.

Moreover, if $\hgamma$ is the diffraction of a translation bounded measure $\mu$ with respect to a van Hove sequence $(A_n)_{n \in \NN}$, statements \ref{itm:NRM}-\ref{itm:volume} are also equivalent to
\begin{enumerate}[resume*]
        \item \label{itm:diffraction} The limit 
        \[
            \lim_{x\rightarrow\infty} \lim_{n\rightarrow\infty} \frac{1}{\vol(A_n)} \int_{A_n} \mu * \varphi (x + y) \overline{\mu * \varphi (y)} \,\dd y \ts ,
        \]
        exists for all $\varphi \in \Cc(G)$,
    \end{enumerate}
and in this case, when \ref{itm:NRM}-\ref{itm:diffraction} hold, we have
\[
    \lim_{x\rightarrow\infty} \lim_{n\rightarrow\infty} \frac{1}{\vol(A_n)} \int_{A_n} \mu * \varphi (x + y) \overline{\mu * \varphi (y)} \,\dd y = \hgamma(\{0\})\left|\int_{G} \varphi (t) \,\dd t\right|^2 \ts ,
\]
for all $\varphi \in \Cc(G)$.
\end{theorem}

We also give a further characterization of \ref{itm:diffraction} in the setting of diffraction from uniformly discrete point sets; see Theorem~\ref{thm:ud-diffraction}.
We also derive analogous characterizations when $\gamma$ is nearly Rajchman (as opposed to the Fourier transform); see Theorem~\ref{thm:gamma-nr} and Corollary~\ref{cor:nice}.  Moreover, we prove that the Rajchman and nearly Rajchman properties are equivalent for Fourier transforms measures with uniformly discrete support; see Proposition~\ref{prop:unif-disc-supp-NR-FT}.  

We complete the paper by briefly studying the connection between strongly mixing dynamical systems and nearly Rajchman measures.  It is already known that strongly mixing systems can be characterized in terms of the Rajchman property of spectral measures associated with the orthogonal complement of the constant functions; see \cite[Thm.~4]{Gun1979} for a proof in the general setting of locally compact abelian groups and compare \cite{EFN2015, KT2006, RRS2024}.  
In Appendix~\ref{appendix}, we extend this by providing equivalent characterizations in terms of the nearly Rajchman property. 

The paper is organized as follows.  Section~\ref{sec:preliminaries} provides the required background on the Fourier theory of measures, autocorrelation, and diffraction.  In Section~\ref{sec:measures_vanishing_at_infinity}, we review the relevant theory of measures vanishing at infinity.  We extend the theory of Rajchman measures to the infinite setting in Section~\ref{sec:rajchman_measures} and characterize the Rajchman property in the setting of Fourier transformable measures; see Lemma~\ref{lem:FT-RM-gamma} and Lemma~\ref{lem:FT-RM-hgamma}, respectively.  In Section~\ref{sec:nearly_rajchman_measures}, we study the nearly Rajchman property and its relationship with the Fourier transform, and discuss measures with uniformly discrete support.  Section~\ref{sec:positive_measures} proves general results connecting limit identities of the form \ref{itm:integral} with those of the form \ref{itm:volume}. Section~\ref{sec:nearly_rajchman_diffraction} provides further characterizations specific to the case of diffraction; see Theorem~\ref{thm-diff-nr} and Theorem~\ref{thm:ud-diffraction}.  In Section~\ref{sec:nearly-rajchman-measures-in-Rd}, we look at measures which are rotationally invariant and radially concentrated. Lastly, in Appendix~\ref{appendix}, we discuss the connection between nearly Rajchman measures and the strongly mixing property in the context of dynamical systems.

% Related reference: \cite{Sol2025}

\section{Preliminaries}\label{sec:preliminaries}

Let $G$ be a Hausdorff locally compact abelian group and let $\Cc(G)$ denote the space of continuous, compactly supported functions on $G$.  The measures of interest in diffraction theory are the linear functionals $\mu:\Cc(G) \rightarrow 
\CC$ satisfying the condition that, for every compact set $K\subseteq G$, there is a constant $a_K$ such that the inequality
\begin{equation}\label{eq:measure-def}
    |\mu(\varphi)|\leq a_K \|\varphi\|_\infty \ts ,
\end{equation}
for all $\varphi\in\Cc(G)$ with $\supp(\varphi)\subseteq K$, where $\|\varphi\|_\infty \deq \sup_{x \in G} |\varphi(x)|$. We denote the space of such measures by $\M(G)$.  
Equivalently, by the Riesz Representation Theorem \cite[Thm.~2.14]{Rud1987}, these are the complex linear combinations of positive regular Borel measures. 

We say that a measure $\mu$ is \emph{positive} if, for all nonnegative functions~${\varphi \in \Cc(G)}$, we have ${\mu(\varphi) \geq 0}$.  We denote the space of positive measures by~$\Mpos(G)$. We say that $\mu$ is \emph{finite} if 
\[
    \ver \mu \ver \deq |\mu|(G) < \infty \ts .
\]
Here, $|\mu|$ denotes the variation measure associated with $\mu$, which is the unique positive measure such that $\mu = f |\mu|$ for a measurable function $f:G \rightarrow \CC$ with~${|f(x)| = 1}$ for $|\mu|\text{-a.e.} \ x \in G$; see \cite[Thm.~6.5.6]{Ped1989}.
We denote the space of finite measures by $\m(G)$.
We will sometimes use the phrase \emph{infinite measures} to contrast with the finite case.

Let $\Cb(G)$ be the space of bounded and continuous functions on $G$, and let $\Cu(G)$ be the space of uniformly continuous and bounded functions on $G$.  

If $G$ is noncompact, we say that a function~${f:G \rightarrow \CC}$ converges to~${L\in \CC}$ at infinity if for all $\eps>0$ there exists a compact set $K_\eps$ such that for all $x\notin K_\eps$, we have 
\[
    |f(x) - L| < \eps \ts .
\]
In this case, we write $\lim_{x\rightarrow\infty} f(x) = L$.  However, if $G$ is compact, one can always choose $K_\eps = G$, so the ``limit at infinity'' exists for any value of $L$ by vacuity. Therefore, when considering limits at infinity, we always \textbf{assume that $G$ is noncompact}.
 
Clearly, when $G$ is noncompact and $L \in \CC$, we have $
\lim_{x\rightarrow \infty} f(x) = L$ if and only if $\lim_{x\rightarrow\infty} f(x) - L = 0$.
In particular, when $f$ is continuous, we have 
\[
    \lim_{x\rightarrow \infty} f(x) = L \Longleftrightarrow f(x) - L \in \Cz(G) \ts .
\] 
Moreover, in this case, we have $f\in \Cu(G)$. We say that a function $f:G \rightarrow \CC$ with $\lim_{x\rightarrow\infty} f(x) = 0$  \emph{vanishes at infinity}.  We write $\Cz(G)$ to denote the space of continuous functions with this property. 

Note that the space $\Cz(G)$ is a closed subspace of~${\Cu(G)}$; we will use this fact several times throughout.

% \begin{remark}\label{rem-33}
%     If $f$ is continuous, then $\lim_{x\rightarrow \infty} f(x) = L \Longleftrightarrow f(x) - L \in \Cz(G)$. Moreover, in this case, we have $f\in \Cu(G)$. 
% \end{remark}

% \begin{remark}
%     Assume that $\lim_{x\rightarrow\infty} f(x) = L$.  Then 
%     \[
%     \{x \in G \,:\, f(x) \neq L\} = \bigcup_{n\in\NN}\{x\in G\,:\, |f(x) - L| \geq \tfrac{1}{n}\}\ts .
%     \]
%     In particular, $G$ has a clopen (open and closed) $\sigma$-compact subgroup $G'$ with the property that $f(x) = L$ for every $x \notin G'$.
% \end{remark}
% }

\subsection{Measures and Fourier theory}

Given a function $f: G \rightarrow \CC$, we write $f^\dagger$ to denote the function $f^\dagger(x) = f(-x)$ and $\widetilde{f}$ for the function $\widetilde{f}(x) = \overline{f^\dagger(x)}$.  Similarly, we write $\mu^\dagger$ to denote the measure defined by~$\mu^\dagger(\varphi) = \mu(\varphi^\dagger)$ for all~${\varphi \in \Cc(G)}$, and~$\widetilde{\mu}$ for the measure defined by $\widetilde{\mu}(\varphi) = \overline{\mu(\widetilde{\varphi})}$ for all $\varphi \in \Cc(G)$. 

We say that $\mu \in \M(G)$ is \emph{translation bounded} if 
\[
\|\mu\|_K\deq \sup_{x\in G} |\mu|(x+K) < \infty
\]
for all compact sets $K\subseteq G$, where $x+K$ denotes the translation of $K$ by $x$.  We denote the space of translation-bounded measures by $\Minf(G)$.

It is known that the map $\| \cdot \|_K: \Minf(G) \rightarrow [0,\infty)$ defines a norm under which~$\Minf(G)$ is a Banach space when $K$ is a compact neighbourhood of $0$; see \cite[p.~32]{BM2004} and compare \cite[Thm.~2.3]{AG1990}.  Moreover, the following easy observation relating the norm $\|\cdot\|_K$ to the total variation norm holds. 

\begin{proposition}\label{prop:TV-K-norm}
Let $\mu \in \Minf(G)$ and let $\varphi \in \Cc(G)$.  If $K \subseteq G$ is compact with nonempty interior, then there exist constants $A_\varphi, B_\varphi > 0$ such that
\[
    A_\varphi \ver \varphi \mu \ver \leq \| \varphi \mu \|_K \leq B_\varphi \ver \varphi \mu \ver \ts .
\]
\end{proposition}
To see the first inequality in Proposition~\ref{prop:TV-K-norm}, simply cover the support of~$\varphi$ with finitely many translates of $K$; the second inequality is trivial from the definitions.

Given a measure $\mu \in \M(G)$ and a function $f:G \rightarrow \CC$, we define the convolution~$\mu * f$ to be the function given by 
\[
    \mu * f (x) \deq \int_G f(x - t) \ts \dd \mu(t)\ts ,
\]
provided that this integral exists and is finite for all $x \in G$.

If $\varphi \in \Cc(G)$, then the convolution $\mu * \varphi$ is continuous.  The proof of this fact is straightforward and follows from the inequality
\[
    |\mu*\varphi(x) - \mu*\varphi(y)| \leq \int_{x+W} |\varphi(x - t) - \varphi(y-t)| \ts \dd |\mu|(t) \ts , 
\]
where $W = U - \supp(\varphi)$ and $U$ is any compact neighbourhood of $0$ such that~${y-x \in U}$.  

Moreover, convolutions provide the following alternate characterization of translation-bounded measures, a proof of which can be found in \cite[Prop.~4.9.21]{MS2017} or \cite[Thm.~1.1]{AG1974}.

\begin{proposition}\label{prop:TB-Cu}
Let $\mu \in \M(G)$.  Then the following are equivalent:
\begin{enumerate}[label=(\roman*)]
\item $\mu \in \Minf(G)$;
\item $\mu * \varphi \in \Cu(G)$ for all $\varphi \in \Cc(G)$;
\item $\mu * \varphi$ is bounded for all $\varphi \in \Cc(G)$. 
\end{enumerate}

\end{proposition}

Since $\mu * \varphi$ is continuous for any $\mu \in \M(G)$ and $\varphi \in \Cc(G)$, we also have:

\begin{corollary}\label{cor:lim-implies-tb}
If $\mu \in \M(G)$ is such that $\lim_{x\rightarrow \infty} \mu * \varphi (x)$ exists for all $\varphi \in \Cc(G)$, then $\mu \in \Minf(G)$. 
\end{corollary}

For positive measures, we have the following stronger version of Corollary~\ref{cor:lim-implies-tb}.  Indeed, we show in the following lemma that we can replace $\Cc(G)$ with the subspace $\Kt(G) = \vspan\{\varphi*\tilde{\varphi} \,:\, \varphi \in \Cc(G)\}$ when the measure $\mu$ is positive. 

\begin{lemma}\label{lem:pos-K2-TB}
If $\mu \in \Mpos(G)$ is such that $\lim_{x \rightarrow \infty} \mu * \varphi (x)$ exists for all $\varphi \in \Kt(G)$, then $\mu \in \Minf(G)$. 
\end{lemma}

\begin{proof}
Let $\mu \in \Mpos(G)$ and assume that $\lim_{x \rightarrow \infty} \mu * \varphi (x)$ exists for all $\varphi \in \Kt(G)$. Fix a compact set $K \subseteq G$ and select $\varphi \in \Kt(G)$ such that $\varphi^\dagger \geq 1_{K}$.  

Since $\varphi \in \Kt(G) \subseteq \Cc(G)$, we have that $\mu * \varphi$ is continuous, so our assumption that the limit at infinity exists implies that it is also bounded.  Moreover, we have  
\[
    0 \leq \mu(x+K) \leq \mu*\varphi(x) \leq \|\mu * \varphi\|_\infty \ts ,
\]
for all $x \in G$, i.e, we have $\|\mu\|_K \leq \|\mu * \varphi \|_\infty$.
Thus, the map $x \mapsto \mu(x+K)$ is bounded, which implies that $\mu$ is translation bounded. 
\end{proof}

More generally, we define the convolution of measures $\mu, \nu \in \M(G)$ by
\[
    \mu * \nu (\varphi) = \int_G \int_G \varphi(s+t)\ts \dd \mu(s) \dd \nu(t) \ts ,
\]
for all $\varphi \in \Cc(G)$, provided that the map $(s,t) \mapsto \varphi(s+t)$ is integrable with respect to $|\mu| \times |\nu|$.  For finite measures, this integrability condition always holds \cite[Thm.~1.2]{AG1974}, and the convolution is well-defined. 

We define the Fourier transform of an integrable function $f \in L^1(G)$ by
\[
    \hf(\chi) \deq \int_G \overline{\chi(t)} f(t) \, \dd t\ts ,
\]
and extend this in the usual way to an isometry $\ \hat{\cdot}: L^2(G) \rightarrow L^2(\hG)$.  

We say that a measure $\mu\in\M(G)$ is \emph{Fourier transformable} if and only if there exists a measure $\nu \in\M(\hG)$ such that $\cvarphi \in L^1(\nu)$ and
\[
\mu(\varphi) = \nu(\cvarphi\ts)\ts ,
\]
for all $\varphi \in \Kt(G)$.
In this case, we say that $\hmu \deq \nu$ is the Fourier transform of $\mu$.
This is one of several equivalent characterizations of Fourier transformability for measures; see \cite[Prop.~3.9]{RS2017a} for details.

Let us note here in passing that $\Kt(G)$ is closed under the map $\varphi \mapsto \varphi^\dagger$.  Thus, we have that $\cvarphi \in L^1(\hgamma)$ for all $\varphi \in \Kt(G)$ if and only if $\hvarphi\in L^1(\hgamma)$ for all $\varphi \in \Kt(G)$.  

We denote the space of Fourier transformable measures by $\M_T(G)$, and the space of measures which are both translation bounded and Fourier transformable by $\MinfT(G)$. 
Recall that the Fourier transform of a measure is always translation bounded \cite[Thm.~2.5]{AG1974}, a fact which we will often employ.  

\begin{remark}\label{rem:FT-not-TB}
    There exist Fourier transformable measures which are not translation bounded. An example of such a measure is provided in \cite[Prop.~7.1]{AG1974}; compare \cite[Lem.~3.4]{BS2023}.  More specifically, the authors construct an example of a positive definite measure $\gamma \in \M(\RR)$ which is not translation bounded. Inspection of the proof reveals that $\hgamma$ is absolutely continuous, which we will later see implies that $\hgamma$ is a Rajchman measure.
\end{remark}

At this point, it should be emphasized that not all measures are twice Fourier transformable.  Indeed, a measure $\gamma \in \M(G)$ is twice Fourier transformable if and only if $\gamma \in \MinfT(G)$ \cite[Thm.~8.8]{FRSS2024}.  Moreover, in this case, we get the Fourier inversion formula $\widehat{\widehat{\gamma}} = \gamma^\dagger$ \cite[Thm.~4.9.28]{BG2017}.  

We also have the following density result, which will be useful in Section~\ref{sec:Rajchman-FT}:

\begin{proposition}\label{prop:MT-K2-dense}
Let $\mu \in \MT(G)$.  Then $\{\hvarphi \,:\, \varphi \in \Kt(G)\}$ is dense in $L^1(|\hmu|)$.
\end{proposition}

Regarding the convolution theorem for measures, we have the following:

\begin{proposition}[{\cite[Prop.~2.4]{AG1974}}]\label{prop:FT-conv}
If $\gamma \in \MT(G)$ and $\varphi \in \Kt(G)$, then $\hvarphi$ and~$\hgamma$ are convolvable as measures, and 
$\hgamma * \hvarphi = (\varphi \ts \gamma)^\phat$.
\end{proposition}

Moreover, we have the following proposition, which follows from \cite[Thm.~2.3]{AG1974} and its proof:

\begin{proposition}\label{prop:FT-conv-2}
Let $\mu\in \M(G)$.  Then $\mu \in \MT(G)$ if and only if, for all~${\varphi \in \Kt(G)}$, there exists some $\nu_\varphi \in \m(\hG)$ such that $\mu * \varphi = \widecheck{\nu_\varphi}$.  Moreover, in this case, we have $\nu_\varphi = \hvarphi \ts \hmu$.
\end{proposition}

The following is a trivial but convenient consequence of Proposition~\ref{prop:FT-conv-2}.  

\begin{corollary}\label{cor:FT-conv}
    Let $\mu \in \M(G)$ and $\nu \in \M(\hG)$.  Then $\mu \in \MT(G)$ with Fourier transform $\hmu = \nu$ if and only if $\hvarphi\ts \nu \in \m(\hG)$ and $
        \lt(\hvarphi\ts \nu\rt)^{\pcheck} =  \mu * \varphi$ for all~${\varphi\in \Kt(G)}$. 
\end{corollary}

Since the Fourier transform of any finite measure is bounded and uniformly continuous (see, for example, \cite[Lem.~4.8.3]{MS2017}), we also have the following:

\begin{corollary}\label{cor:FT-cont}
If $\gamma \in \MT(G)$ and $\varphi \in \Kt(G)$, then the following statements hold:
\begin{enumerate}[label=(\alph*)]
    \item $\gamma * \varphi \in \Cu(G)$;
    \item $\hgamma * \hvarphi \in \Cu(\hG)$.
\end{enumerate}
\end{corollary}

\begin{proof}
To show (a), we apply Corollary~\ref{cor:FT-conv} to obtain that $\hvarphi\ts\hgamma$ is a finite measure satisfying $\lt(\hvarphi\ts\hgamma\rt)^{\pcheck} =  \gamma * \varphi$.  In particular, we have that $\gamma * \varphi$ is the Fourier transform of the finite measure $(\hvarphi \ts \hgamma)^\dagger$, and is therefore in $\Cu(G)$.

For (b), apply Proposition~\ref{prop:FT-conv} and observe that $\varphi \ts \gamma$ is finite.
\end{proof}

We conclude this section by recalling the Lebesgue decomposition for measures, which follows from elementary measure theory and the Lebesgue--Radon--Nikodym theorem (see, for example, \cite[pp.~121--123]{Rud1987}). Let $\delta_x$ denote the Dirac measure at $x \in G$. We say that a measure $\mu \in \M(G)$ is \emph{pure point} if $\mu = \sum_{x \in \Lambda} c_x\delta_{x}$ for some countable set $\Lambda \subseteq G$ and constants $c_x \in \CC$.  When~$G$ is $\sigma$-compact and nondiscrete, a measure $\mu \in \M(G)$ admits a unique decomposition as
\begin{equation}\label{eq:leb-decomp}
    \mu = \mu_{\pp} + \mu_{\scont} + \mu_{\ac} \ts ,
\end{equation}
where $\mu_{\pp}$ is pure point, $\mu_{\scont}$ is singular relative to $\theta_G$ with $\mu_{\scont}(\{x\})=0$ for all $x \in G$, and $\mu_{\ac}$ is absolutely continuous with respect to $\theta_G$; compare \cite[Thm.~8.3]{BG2013}.  We refer to~$\mu_{\scont}$ as the \emph{singular continuous} component.  

%%%%%%%%

\subsection{Autocorrelation and diffraction}

In this section, we briefly review our framework for the diffraction of measures via autocorrelation.  

Recall that a \emph{van Hove sequence} $\cA = (A_n)^{}_{n\in \mathbb{N}}$ in $G$ is a sequence of compact Borel sets $A_n\subseteq G$ with positive Haar measure such that, for any compact set~${K\subseteq G}$,  the limit 
\[
    \lim_{n\to \infty} \frac{\vol(\partial^K(A_n))}{\vol(A_n)} = 0 \ts ,
\]
where
\[
    \partial^K(A_n) \, = \, ((K+A_n)\backslash A_n^\circ) \cup ((-K + \overline{G \backslash A_n})\cap A_n) \ts,
\]
denotes the $K$-boundary of $A_n$, and $A_n^\circ$ denotes the interior of $A_n$.  Note that~$G$ is~$\sigma$-compact if and only if there exists a van Hove sequence in $G$; see \cite[p.~249]{Sch2000} and \cite[Prop.~B.6]{SS2021}.  Moreover, it is known that, when $G$ is noncompact, a van Hove sequence must satisfy $\vol(A_n)\rightarrow \infty$ as $n \rightarrow \infty$; this is shown in the proof of \cite[Thm.~2.10]{LSS2020}.

To construct the diffraction of a measure $\mu \in \Minf(G)$, we must first fix a van Hove sequence $\cA$, as different choices of $\cA$ can lead to different diffraction measures.  We then define the diffraction of $\mu$ to be the Fourier transform $\hgamma$ of the autocorrelation measure $\gamma$ of $\mu$, which is defined as follows.

\begin{definition}
    Let $\cA=(A_n)_{n\in\NN}$  be a van Hove sequence in $G$ and let $\mu \in \M(G)$.  The \emph{autocorrelation of $\mu$ along $\cA = (A_n)_{n \in \NN}$} is the limit $\gamma \deq \lim_{n\rightarrow \infty} \gamma_n$ in the vague topology on $\M(G)$, where
    \[
        \gamma_n \deq \frac{\mu|_{A_n} * \widetilde{\mu|_{A_n}}}{\vol(A_n)} \ts,
    \]
    provided that this limit exists.
    Here, $\mu|_{A_n}$ denotes the restriction of $\mu$ to $A_n$.  We will refer to the measures $
    (\gamma_n)_{n \in\NN}$ as the sequence of \emph{approximating autocorrelations} of $\gamma$ along $\cA$.
\end{definition}

\begin{remark}
When $\mu \in \Minf(G)$, the autocorrelation can be expressed in terms of the reflected Eberlein convolution introduced in \cite{LSS2024b} as $\gamma = \lb \mu, \mu \rb$.
It may also be expressed in terms of the Eberlein convolution of measures via $\gamma = \mu \circledast_{\cA} \widetilde{\mu}$; see \cite[Cor.~4.8]{LSS2024b}.  However, when working with diffraction, the reflected Eberlein convolution is much more convenient. 
\end{remark}

The existence of the autocorrelation along a given van Hove sequence can be fully characterized by a volume-averaged limit in terms of convolutions of $\mu$ with functions in $\Cc(G)$, as shown in the following.

\begin{proposition}[{\cite[Prop.~1.3]{LSS2020}}]\label{prop:double-conv}
Let $G$ be $\sigma$-compact and let $\mu\in \Minf(G)$.  Then the autocorrelation $\gamma$ of $\mu$ along a van Hove sequence $\cA = (A_n)_{n \in \NN}$ exists if and only if for all $\varphi,\psi \in \Cc(G)$, the following limit exists:
\begin{equation}\label{eq:double-conv-lim}
    \lim_{n\rightarrow\infty} \frac{1}{\vol(A_n)} \int_{A_n} \mu * \varphi (y) \cdot \overline{\mu * \psi (y)} \,\dd y \ts .
\end{equation}
In this case, the limit \eqref{eq:double-conv-lim} is equal to $\gamma * \varphi * \widetilde{\psi}(0)$.
\end{proposition}   

Recall that, for a Hausdorff locally compact abelian group $G$, we have that $G$ is metrizable if and only if $\hG$ is $\sigma$-compact, and that $G$ is $\sigma$-compact if and only if $\hG$ is metrizable.  Moreover, the following are equivalent: 
\begin{enumerate}[label=(\roman*)]
\item $G$ is second countable;
\item $G$ is $\sigma$-compact and metrizable;
\item $\hG$ is second countable.
\end{enumerate}
For further details, see \cite[Rem.~1.2]{LS2026}.

In the case when $G$ is second countable and $\mu \in \Minf(G)$, we also have that the autocorrelation $\gamma$ of $\mu$ always exists along a subsequence of $\cA$; see \cite[Lem.~4.14]{LSS2024b}.  Note that one can also approach diffraction via nets when $G$ is not second countable; in this case, one gets existence of the autocorrelation along a subnet.  An example where the sequence of approximating autocorrelations has no convergent subsequence was provided in \cite[Ex.~B.7]{SS2021}, illustrating the necessity of second countability for working with sequences.

We will work with sequences for simplicity, and to align with the majority of the literature.  Thus, whenever we discuss diffraction, we will make the assumption that $G$ is second countable and that $\mu$ is translation bounded. Moreover, we will always assume that a convergent sequence of approximating autocorrelations has already been selected and use the notation $\gamma_n$ and $A_n$ to refer to this sequence and the corresponding van Hove sequence.

Since the autocorrelation is always positive definite by construction, it is always Fourier transformable as a measure\footnote{It is easy to show that this follows from Bochner's theorem and Proposition~\ref{prop:FT-conv-2}.}, and has a positive Fourier transform \cite[Thm.~4.11.5]{MS2017}, compare \cite[Thm.~4.5]{BF1975}. Moreover, when $\mu$ is translation bounded, so is the autocorrelation; see \cite[Lem.~4.14,~Cor.~4.8]{LSS2024b}.  Given an autocorrelation~$\gamma$ of $\mu$, we define the diffraction of $\mu$ along $\cA$ to be this Fourier transform.

\begin{definition}
Let $G$ be second countable and let $\mu \in \Minf(G)$.  If $\gamma$ is the autocorrelation of $\mu$ along a van Hove sequence $\cA = (A_n)_{n \in \NN}$, then we refer to the positive measure $\hgamma$ as the \emph{diffraction of $\mu$ along $\cA$}.
\end{definition}

\subsection{Weakly almost periodic functions}

We say that a function $f \in \Cu(G)$ is \emph{weakly almost periodic} if the closure in the weak topology of the set
\[
    \{T_xf \,:\, x \in G\} \ts ,
\]
is compact, where $T_xf(y) \deq f(y-x)$.  We write $\weak(G)$ for the space of weakly almost periodic functions on $G$.  It was shown in \cite{Ebe1949} that 
\begin{equation}\label{eq:WAP}
    \Cz(G) \subseteq \weak(G) \ts ,
\end{equation}
and that the \emph{mean} of every such function, as defined by
\[
    M(f) \deq \lim_{n\rightarrow\infty} \frac{\int_{A_n} f(x+t) \ts \dd \theta_G(t)}{\vol(A_n)}  \ts ,
\]
exists uniformly in $x \in G$.  Here, $(A_n)_{n \in \NN}$ is a van Hove sequence, but for weakly almost periodic functions, this limit does not depend on the choice of van Hove sequence.  Moreover, when $G$ is not $\sigma$-compact, the same holds for van Hove nets.  

We say that a function $f \in \weak(G)$ with $M(|f|) = 0$ is \emph{null weakly almost periodic}, and denote the space of such functions by $\weak_0(G)$.

The following is known, but there is no suitable citation so we include the proof.

\begin{lemma}\label{lem:Cz-WAP0}
If $G$ is noncompact, then
$\Cz(G)\subseteq  \weak_0(G)$ holds.
\end{lemma}

\begin{proof}
In what follows, we use van Hove sequences instead of nets, but the same approach works via van Hove nets when $G$ is not $\sigma$-compact.

Let $f \in \Cz(G)$. We already have \eqref{eq:WAP}, so it remains to show that~${M(|f|) = 0}$.  Given $\eps > 0$, there exists some compact set $K_\eps$ such that $|f(x)| < \eps / 2$ for all~${x \in G \backslash K_\eps}$.  Recall that $\vol(A_n) \rightarrow \infty$ and observe that
\begin{align*}
    \frac{\int_{A_n} |f(t)| \ts \dd \theta_G(t)}{\vol(A_n)}  &= \frac{\int_{K_\eps \cap A_n} |f(t)| \ts \dd \theta_G(t) + \int_{A_n \backslash K_\eps} |f(t)| \ts \dd \theta_G(t)}{\vol(A_n)} \\ 
    & < \frac{\|f\|_\infty \vol(K_\eps)}{\vol(A_n)}  + \frac{\eps}{2}\ts .
\end{align*}
It is clear that the first term will also be less than $\frac{\eps}{2}$ for $n$ sufficiently large.  Therefore, the limit in question vanishes.
\end{proof}

\subsection{Radially Concentrated Measures}

In $\RR^d$ with $d \geq 2$, we say that a measure $\mu$ is rotationally invariant if $\mu$ satisfies $\mu(\varphi \circ P) = \mu(\varphi)$ for all ${P \in \SO(d)}$ and~${\varphi \in \Cc(\RR^d)}$. 

A radial analogue of the Lebesgue decomposition given in \eqref{eq:leb-decomp} was introduced in \cite{KM2025}, which we recall here.

\begin{definition}\label{def:radially-concentrated}
For $d \geq 2$, let $\Sph^{d-1}_r$ denote the sphere of radius $r$ centered at the origin in $\RR^d$. Let $\mu \in \M(\RR^d)$.  Then 
\begin{enumerate}[label=(\alph*)]
\item $\mu$ is \emph{radially concentrated} if $\mu$ is concentrated on $\bigcup_{r\in A}\Sph^{d-1}_r$ for some countable set $A\subseteq [0,\infty)$.
\item $\mu$ is \emph{radially dispersed} if $|\mu|(\Sph^{d-1}_r) = 0$ for all $r \geq 0$.
\end{enumerate}
\end{definition}

Every measure $\mu \in \M(\RR^d)$ has a unique decomposition as 
\[
    \mu \,= \, \mu^{}_{\rc}+\mu^{}_{\rd} \ts ,
\]
where $\mu^{}_{\rc}$ is radially concentrated and~$\mu^{}_{\rd}$ is radially dispersed; see \cite[Prop.~5.6]{KM2025}.  Moreover, $\mu$ is rotationally invariant and radially concentrated if and only if
\[
    \mu = \sum_{r \in A}c_r\theta_r \ts ,
\]
for some countable set $A \subseteq [0,\infty)$ with coefficients $c_r \in \CC$, where $\theta_r$ denotes the uniform probability measure on $\Sph^{d-1}_r$.

\section{Measures vanishing at infinity}\label{sec:measures_vanishing_at_infinity}

We now introduce the space of measures vanishing at infinity, recall some of its properties, and slightly strengthen some known results.

\begin{definition}[Measures vanishing at infinity]\label{def:vanishing-unbounded} 
    We say that a measure $\mu\in\M(G)$ is \emph{vanishing at infinity} if $\mu * \varphi \in \Cz(G)$ for all $\varphi \in \Cc(G)$.  We denote the set of all such measures by $\Mz(G)$.
\end{definition}

\begin{remark}
    The space $\Mz(G)$ has the following properties \cite{SS2019}:
    \begin{enumerate}[label=(\alph*)]
    \item $\m(G) \subseteq \Mz(G) \subseteq \Minf(G)$. 
    \item $\Mz(G) \cap \Cu(G) = \Cz(G)$.% \cite[Prop.~21]{SS2019}.
    %\item If $\mu \in \Minf(G)$ and $\Lambda \deq \supp(\mu)$ is uniformly discrete, then $\mu \in \Mz(G)$ if and only if for every $\eps > 0$, there exists a compact set $K_\eps \subseteq G$ such that% \cite[Prop.~23]{SS2019}
    %$|\mu(\{x\})| < \eps$ for all  $x \in \Lambda \backslash K_\eps$.
    \end{enumerate}
\end{remark}

In what follows, we will need to utilize several equivalent characterizations of measures vanishing at infinity.  
When working with translation bounded measures, the following property of the \emph{Wiener algebra} $\W(G)$ will be very helpful for this purpose.  For the sake of brevity, we omit the definition of $\W(G)$ and instead refer the reader to \cite[Def.~\,4.1]{FRSS2024} for details.  We recall the following theorem:

\begin{theorem}[{\cite[Thm.~7.1]{FRSS2024}}]\label{thm:conv-W}
Let $\mu \in \Minf(G)$.  For any~${f\in \W(G)}$, we have $f \in L^1(|\mu|)$ and $\mu*f \in \Cu(G)$. In particular, $\mu * \varphi \in \Cu(G)$ for any $\varphi \in \Cc(G)$.
\end{theorem}

The following allows us to apply Theorem~\ref{thm:conv-W} for functions in $\Cc(G)$ or $\KL(G)$:

\begin{proposition}[{\cite[p.\,21]{FRSS2024}}] 
    Both $\Cc(G)$ and\footnote{It follows trivially from the definition of the Wiener algebra that $\Cc(G)$ is a subspace.} 
    \[
        \KL(G) \deq \{\varphi \in \Cc(G)\,:\,\hvarphi\in L^1(\hG)\} \ts ,
    \]
    are subspaces of $\W(G)$.
\end{proposition}

We now apply Theorem~\ref{thm:conv-W} to strengthen \cite[Lem.~13]{SS2019}.

\begin{lemma}\label{lem:approx-id}
    Let $\mu \in \Minf(G)$ and let $\psi_\alpha \in \Cc(G)$ be an approximate identity for~${(\Cu(G), \| \cdot \|_\infty)}$, i.e., a net in $\Cc(G)$ such that 
    \[
    \|f*\psi_\alpha - f\|_\infty \rightarrow 0   \ts ,
    \] 
    for all $f \in \Cu(G)$. Then, the following are equivalent:
    \begin{enumerate}[label=(\roman*)]
        \item   $ \mu \in \Mz(G)$;
        \item   $ \mu*f \in \Cz(G)$ for all $f \in \W(G)$;
        \item $ \mu*\psi_\alpha \in \Cz(G)$ for all $\alpha$;
        \item $ \mu*\varphi \in \Cz(G)$ for all $\varphi \in \Kt(G)$.
    \end{enumerate}
\end{lemma}

\begin{proof}
    (i) $\Rightarrow$ (ii):  Assume that $\mu \in \Mz(G)$ and let $f \in \W(G)$. 
     By Theorem~\ref{thm:conv-W}, we have that $\mu*f \in \Cu(G)$, so
    \[
    \|(\mu * f) * \psi_\alpha - \mu * f \|_\infty  = \|(\mu * \psi_\alpha)*f - \mu * f\|_\infty\rightarrow 0\ts .
    \]
    Since $\mu \in \Mz(G)$, we have $\mu * \psi_\alpha \in \Cz(G)$ for all $\alpha$.  It also follows from Theorem~\ref{thm:conv-W} that $f \in L^1(G)$, so $(\mu * \psi_\alpha)*f \in \Cz(G)$.  Hence, we have that $\mu * f$ is a uniform limit of functions in $\Cz(G)$.  Since $\Cz(G)$ is closed in $(\Cu(G), \|\cdot\|_\infty)$, we get ~$\mu * f \in \Cz(G)$.

    (ii) $\Rightarrow$ (iii): This is obvious since $\Cc(G) \subseteq \W(G)$.

    (iii) $\Rightarrow$ (iv):  Assume that $\mu*\psi_\alpha \in \Cz(G)$ for all $\alpha$ and let $\varphi \in \Kt(G)$.  By Theorem~\ref{thm:conv-W}, we have $\mu*\varphi \in \Cu(G)$.  By the approximate identity property, we have
    \[
    \|(\mu*\varphi)*\psi_\alpha - \mu*\varphi\|_\infty  \rightarrow 0 \ts .
    \]
    Moreover, by assumption we have that $\mu*\psi_\alpha\in\Cz(G)$ and $\varphi \in\Cc(G)$, so 
    \[
        (\mu*\psi_\alpha)*\varphi = (\mu*\varphi)*\psi_\alpha \in \Cz(G) \ts ,
    \]
    for all $\alpha$. Therefore, $\mu*\varphi$ is a uniform limit of functions in $\Cz(G)$, so $\mu*\varphi \in \Cz(G)$.

    (iv) $\Rightarrow$ (i): 
    Assume that (iv) holds and let $\varphi \in \Cc(G)$ be arbitrary.  We aim to show that $\mu * \varphi \in C_0(G)$.  By Theorem~\ref{thm:conv-W}, we have that $\mu * \varphi \in \Cu(G)$.  By the approximate identity property, we have
    \[
    \|(\mu * \varphi) * \psi_\alpha - \mu * \varphi \|_\infty  = \|\mu * (\varphi * \psi_\alpha) - \mu * \varphi \|_\infty\rightarrow 0\ts .
    \]
    Moreover, for each $\alpha$, we have $\varphi * \psi_\alpha \in \Kt(G)$ so $\mu*(\varphi*\psi_\alpha)\in \Cz(G)$.  This shows that $\mu * \varphi$ is a uniform limit of functions in $\Cz(G)$.  Therefore, $\mu * \varphi \in \Cz(G)$.

     % (iv) $\Rightarrow$ (i): Let $\varphi \in \Cc(G)$. Then, $\mu*\varphi \in \Cu(G)$ and hence 
     % \[
     % \| (\mu*\varphi)*\psi_\alpha - \mu*\varphi \|_\infty \rightarrow 0 \ts .
     % \]
     % Moreover, $\mu*\psi_\alpha \in \Cz(G)$ by assumption and $\varphi \in \Cc(G)$, so we have 
     % \[(\mu*\varphi)*\psi_\alpha = (\mu * \psi_\alpha)*\varphi \in \Cz(G) \ts .\]
     % Since $\Cz(G)$ is closed in $(\Cu(G), \| \cdot \|_\infty)$, the claim follows. 
\end{proof}

% \begin{remark}
%     More generally, the above proof shows that for $\mu \in \Minf(G)$ and any approximate identity $\psi_\alpha$ for $(\Cu(G),*)$, we have
%     \[
%     \mu \in \Mz(G) \Longleftrightarrow \mu*\psi_\alpha \in \Cz(G) \quad \forall \alpha \ts .
%     \]
% \end{remark}

The following slightly improves \cite[Rem.~11]{SS2019}:

\begin{lemma}\label{lem:Mz-equiv}
    Let $\mu \in \Mpos(G)$.  Then the following are equivalent: 
    \begin{enumerate}[label=(\roman*)]
        \item $\mu \in \Mz(G)$;
        \item For all bounded, compactly supported and Borel measurable functions $\varphi$ on $G$, we have 
        \[
        \lim_{x \to \infty} \mu*\varphi(x)=0 \ts;
        \]
        \item For all precompact Borel sets $B\subseteq G$ we have 
        \[
        \lim_{x \to \infty} \mu(x+B) =0 \ts;
        \]
        \item For all compact sets $K$  we have 
        \[
        \lim_{x \to \infty} \mu(x+K) =0 \ts .
        \]
    \end{enumerate}
\end{lemma}

\begin{proof}
    (i) $\Rightarrow$ (ii): Assume that $\mu \in \Mz(G)$ and let $\varphi:G\rightarrow \CC$ be an arbitrary bounded, compactly supported and Borel measurable function.  There exists some non-negative function $\psi \in \Cc(G)$ such that $|\varphi|\leq \psi$.  Then, we have:
    \[
    |\mu*\varphi(x)| \leq \mu * \psi(x) \qquad \forall x\in G \ts .
    \]
    Moreover, $\mu * \psi \in \Cz(G)$ because $\mu \in \Mz(G)$, so (ii) follows.
    
    (ii) $\Rightarrow$ (iii): Let $B\subseteq G$ be a precompact Borel set. Observe that 
    \[
    \mu(x+B) = \mu * 1_{-B}(x) \qquad x\in G\ts ,
    \]
    and $1_{-B}$ is bounded and compactly supported, so (iii) follows.

    (iii) $\Rightarrow$ (iv): This is obvious.
   
    (iv) $\Rightarrow$ (i): Assume that (iv) holds. Let $\varphi \in \Cc(G)$ and let $K = \supp(\varphi)$. Then 
    \[
    \lim_{x \to \infty} \mu(x-K) =0 \ts .
    \]
Since $\mu$ is positive, for all $x \in G$ we have 
\begin{align*}
\left| \mu *\varphi(x) \right| &= \left| \int_G \varphi(x-t) \dd \mu(t) \right| \leq \| \varphi \|_\infty \cdot \mu(x-K) \ts .  
\end{align*}
It follows that $\mu*\varphi \in \Cz(G)$.
\end{proof}

Since $\left| \mu*\varphi \right| \leq  \left| \mu \right| * |\varphi|$, this also gives us the following.

\begin{corollary} Let $\mu \in \M(G)$.  Then the following are equivalent: 
    \begin{enumerate}[label=(\roman*)]
        \item $|\mu| \in \Mz(G)$;
        \item For all bounded, compactly supported and Borel measurable functions $\varphi$ on $G$, we have 
        \[
        \lim_{x \to \infty} |\mu|*\varphi(x)=0 \ts ;
        \]
        \item For all precompact Borel sets $B\subseteq G$, we have 
        \[
        \lim_{x \to \infty} |\mu|(x+B) =0 \ts ;
        \]
        \item For all compact sets $K$,  we have 
        \[
        \lim_{x \to \infty} |\mu|(x+K) =0 \ts .
        \]
    \end{enumerate}
    Moreover, if $|\mu| \in \Mz(G)$, then $\mu \in \Mz(G)$.
\end{corollary}

\begin{remark} 
    There exist measures $\mu \in \Mz(G)$ with $|\mu|\notin \Mz(G)$; an example of such a measure is given in \cite[Ex.~12]{SS2019}.
\end{remark}

\section{Rajchman measures}\label{sec:rajchman_measures}

In this section, we consider measures whose Fourier transform is vanishing at infinity.  We first recall the classical case of finite measures, then extend this theory to infinite measures.  

\subsection{Finite Rajchman measures}
Rajchman measures are classically defined as follows; see \cite{Lyo1995}.
\begin{definition}\label{def:rajchman}
A finite measure $\mu\in\m(G)$ is called a \emph{Rajchman measure} if~${\widehat{\mu} \in \Cz(\hG)}$.
We denote the space of finite Rajchman measures by $\frm(G)$.
\end{definition}

% More details: When $G$ is compact, every continuous function on $G$ is automatically vanishing at infinity ($K_\eps = G$).  Next, $G$ is discrete if and only if $\hG$ is compact, and in this case, since for a measure $\mu$ on $G$ we have that $\hmu$ is vanishing at infinity automatically, hence Rajchman. 

% Further details:
% By the diffraction paper with Daniel, noncompactness of $\hG$ implies that $|A_n|\rightarrow \infty$. More specifically, you can pick $K_\eps$ fixed such that
% \[
%     \frac{1}{|A_n|} \int_{A_n} |f(t)| \,\dd t \leq \frac{1}{|A_n|} \int_{K_\eps} |f(t)| \,\dd t \rightarrow 0 \ts . 
% \]

% \begin{remark}\label{rem:check}
% For finite measures, we have $\hmu(x) = \cmu(-x)$.  Thus, we have
% \[
% \mu \in \frm(G) \Longleftrightarrow \cmu \in \Cz(G) \ts .
% \]
% \end{remark}

It is easy to see that $\frm(G)$ is a subspace of $\m(G)$.  Moreover, it forms a Banach space with respect to the total variation norm $\ver \cdot \ver$.
\begin{proposition}\label{prop:rm-Banach}
    The space $(\frm(G), \ver \cdot \ver)$ is a Banach space. 
\end{proposition}

\begin{proof}
    We only need to verify that $\frm(G)$ is closed. Let $\mu_n \in \frm(G)$ and let~${\mu \in \m(G)}$ be such that $\ver \mu_n - \mu \ver \rightarrow 0$.  Then 
    \[
    \|\widehat{\mu_n} - \widehat{\mu}\|_{\infty} \leq \ver \mu_n - \mu \ver \rightarrow 0 \ts .
    \]
    Since $\widehat{\mu_n}\in \Cz(\widehat{G})$ and $\Cz(\widehat{G})$ is closed in $\Cu(\widehat{G})$, it follows that $\widehat{\mu} \in \Cz(\widehat{G})$.
\end{proof}

Since every continuous function on a compact group is vanishing at infinity, when $G$ is compact we have $\Mz(G) = \m(G)$.  This implies that when $G$ is a discrete group, every finite measure on $G$ is Rajchman.  The same is true for infinite measures; see Section~\ref{sec:infinite-rajchman-measures} for the relevant definitions. For this reason, we will primarily be interested in nondiscrete groups. 

\begin{remark}\label{rem:discrete-measures}
When $G$ is nondiscrete, the zero measure is the only finite measure that is both pure point and Rajchman.  We defer the proof of this fact to Section~\ref{sec:nearly_rajchman_measures} where it will be needed as groundwork for defining the notion of a nearly Rajchman measure (see Lemma~\ref{lem:R-not-pp}).
\end{remark}

It follows from the Riemann--Lebesgue Lemma that all finite absolutely continuous measures are Rajchman:

\begin{proposition}[{\cite[Thm.~1.2.4\,(a)]{Rud1996}}]\label{prop:RLL} If $\mu$ is a finite measure which is absolutely continuous with respect to the Haar measure $\theta_G$, then $\mu \in \frm(G)$. 
\end{proposition}

On the other hand, there are Rajchman measures which are not absolutely continuous.  For example, when $G = \RR^d$ with $d\geq 2$, consider the uniform probability measure~$\theta_r$ on $\Sph_r^{d-1}$ for $r > 0$; this measure is clearly not absolutely continuous.
It is well known that the Fourier transform of $\theta_r$ satisfies
\begin{equation}\label{eq:theta-FT}
    \widehat{\ts \theta_{r}} (y)  = \Gamma \lt(\tfrac{d}{2}\rt)
    \frac{J_{\frac{d}{2}-1}\bigl( 2 \pi r \| y \| \bigr)}
    {\bigl( \pi r \| y \| \bigr)^{\frac{d}{2} - 1}} \ts ,{}
\end{equation}
which is continuous and vanishing at infinity, so $\theta_r \in \frm(\RR^d)$. In fact, as we will see in Section~\ref{sec:nearly-rajchman-measures-in-Rd}, any rotationally invariant and radially concentrated measure is nearly Rajchman; see Proposition~\ref{prop:Rajchman-Rd-1}.

Next, we recall a result about $\frm(G)$ that 
goes back to Rajchman in the case of $G= \TT$ \cite{Raj1928,Raj1929}.  The statement also appears (without proof) in \cite{Lyo1983}. %[Thm.~1.2]
Since we could not find a suitable reference with a proof in the more general setting of locally compact abelian groups, and since the classical proof is short and works in full generality, we include it here for completeness.  

\begin{theorem}\label{thm:ac} Let $\mu \in \m(G)$ and $\nu \in \frm(G)$. If $\mu \ll \nu$, then $\mu \in \frm(G)$.
\end{theorem}
\begin{proof}
Since $\mu \ll \nu$, there exists some $f \in L^1(\nu)$ such that $\mu=f \nu$.

Let $\eps >0$. Then, there exists some trigonometric polynomial $P$ such that 
\[
\int_{G} \left|f(t) - P(t) \right| \dd |\nu|(t) < \frac{\eps}{2} \ts .
\]
Next, note that if $P =\sum_{k=1}^n c_k \chi_k$ for constants $c_k \in \CC$ and characters $\chi_k$,
then 
\[
\widehat{P\nu\,}=\sum_{k=1}^n c_k T_{\chi_k} \hnu \in \Cz(\hG) \ts .
\]
Therefore, there exists some compact set $K \subseteq \hG$ such that 
\[
\left| \widehat{P\nu\,} (\chi) \right| \leq \frac{\eps}{2} \qquad \forall \chi \notin K \ts .
\]
Then, for all $\chi \notin K$ we have 
\begin{align*}
\left| \widehat{\mu} (\chi) \right|&=\left| \widehat{f\nu} (\chi) \right| \leq \left| \widehat{P\nu \,} (\chi)- \widehat{f\nu} (\chi) \right|+ \left| \widehat{P\nu \,} (\chi)\right| \\
&\leq \left|\int_{G} \overline{\chi(t)} \, \dd (P\nu -f\nu)(t) \right|+\frac{\eps}{2} \\
&\leq \int_{G} \left|\overline{\chi(t)} \right| \, \dd \left|P\nu -f\nu\right|(t) +\frac{\eps}{2} \\
&= \int_{G} |P-f|(t) \, \dd |\nu|(t)+\frac{\eps}{2} < \eps \ts .
 \end{align*}
This completes the proof.
\end{proof}

Observe that Proposition~\ref{prop:RLL} is almost a special case of Theorem~\ref{thm:ac}, except for the issue that $\theta_G$ is not a finite measure when $G$ is noncompact.  However, in Section~\ref{sec:infinite-rajchman-measures}, we will see that our generalized definition of Rajchman measures is satisfied by $\theta_G$, allowing us to unify these results.  

\begin{remark}\label{rem:perp}
Recall that~${(\m(G), \ver \cdot \ver, \leq)}$ is a Banach lattice, where we define~${\mu \leq \nu}$ to mean that $\nu - \mu$ is a positive measure. Theorem~\ref{thm:ac} implies that $\frm(G)$ is a band in $\m(G)$.  Moreover, since $\m(G)$ is an order complete Banach Lattice, we have that $\frm(G)$ is a projection band in $\m(G)$; compare \cite[Cor.~5.2.23]{Tro2025} or \cite[Prop.~1.2.20\,(ii)]{Mey1991}.
% \[
% \m(G) =  \frm(G) \oplus  \frm(G)^\perp \ts ,
% \]
% where $\frm(G)^\perp$ 
% is the orthogonal complement of $\frm(G)$.
\end{remark}

% Since we have $\mu \ll |\mu| \ll \mu$ for any measure $\mu$, the following is an immediate consequence of Theorem~\ref{thm:ac}.

The following is a convenient consequence of Theorem~\ref{thm:ac}.

\begin{corollary}\label{cor:variation}
Let $\mu \in \m(G)$. Then $\mu \in \frm(G)$ if and only if $|\mu| \in \frm(G)$.
\end{corollary}

Consider now a measure $\mu \in \m(G)$.  We have that $\mu$ has no pure points if and only if $\hmu \in \weak_0(\hG)$ by \cite[Cor.~4.8.9]{BG2017}.  Since~$\hG$ is noncompact if and only if $G$ is nondiscrete, combining this with Lemma~\ref{lem:Cz-WAP0}, we get the following.

\begin{corollary}\label{cor:WAP_0} 
If $G$ is nondiscrete and $\mu \in \frm(G)$, then $\mu(\{x\}) = 0$ for all $x \in G$.
\end{corollary}

% \begin{corollary}\label{cor:f-times-nu}
%  If $\mu \in \frm(G)$ and $f \in L^1(\mu)$, then $f \mu \in \frm(G)$.
% \end{corollary}

\subsection{Infinite Rajchman measures}\label{sec:infinite-rajchman-measures}

We now extend the classical definition of Rajchman measures to infinite measures as follows.

\begin{definition}\label{def:Rajchman-unbounded}
    We say that a measure $\mu\in\M(G)$ is a \emph{Rajchman measure} if 
    \[
    \varphi \mu \in \frm(G)  \ts ,
    \]  
    for all $\varphi \in \Cc(G)$.  We denote the space of Rajchman measures on $G$ by $\RM(G)$.
\end{definition}

Unlike the finite measures, the space of infinite measures is not a normed space with respect to $\ver \cdot \ver$.  However, we still have the following, which follows from Propositions~\ref{prop:TV-K-norm} and~\ref{prop:rm-Banach}:
\begin{corollary}\label{prop:RM-Banach}
    Let $\mu_n \in \RM(G)$ for all $n\in \NN$ and let $\mu \in \M(G)$.  If $K \subseteq G$ is compact with nonempty interior, then 
    \[
    \|\mu_n - \mu \|_K \rightarrow 0 \Longrightarrow \mu \in \RM(G) \ts .
    \]
\end{corollary}

% With our generalized definition of Rajchman measures, it is easy to show that Proposition~\ref{prop:RLL}, i.e., the Riemann--Lebesgue lemma, extends to infinite measures.

% \begin{proposition}\label{prop:RLL-infinite}
%     If $\mu \in\M(G)$ is absolutely continuous with respect to the Haar measure $\theta_G$, then $\mu \in \RM(G)$. 
% \end{proposition}

% \begin{proof}
%     If $\mu$ is absolutely continuous with respect to $\theta_G$, then $\varphi \mu$ is a finite absolutely continuous measure for each $\varphi \in \Cc(G)$. From this and Proposition~\ref{prop:RLL} we get that $\varphi \mu \in \frm(G)$ for all $\varphi \in \Cc(G)$, so $\mu \in \RM(G)$.
% \end{proof}

% In particular, this shows that $\theta_G$ is a Rajchman measure.  

We can also extend Theorem~\ref{thm:ac} to infinite measures as follows.

\begin{corollary}\label{cor:ac-infinite}
    Let $\mu \in \M(G)$ and $\nu \in \RM(G)$.  If $\mu \ll \nu$, then $\mu \in \RM(G)$.  
\end{corollary}

\begin{proof}
If $\mu \ll \nu$, then there is some $f \in \Lloc(\nu)$ such that $\mu = f \nu$.  Now, assume that $\nu \in \RM(G)$.  Then, for any $\varphi \in \Cc(G)$, we have $\varphi \mu \ll \varphi \nu$, so $\varphi \mu \in \frm(G)$  by Theorem~\ref{thm:ac}.  Thus, $\mu \in \RM(G)$.
\end{proof}

\begin{remark}
Corollary~\ref{cor:ac-infinite} also shows that $\RM(G)$ is a band in $\M(G)$.
\end{remark}

In particular, since the Haar measure $\theta_G \in \RM(G)$, we get the Riemann--Lebesgue Lemma for infinite measures as an immediate consequence of Corollary~\ref{cor:ac-infinite}:

\begin{corollary}\label{cor:RLL-infinite}
    Let $\mu \in\M(G)$.  If $\mu$ is absolutely continuous with respect to $\theta_G$, then $\mu \in \RM(G)$. 
\end{corollary}

Thus, we have now unified Proposition~\ref{prop:RLL} with Theorem~\ref{thm:ac} in the framework of infinite measures.  Moreover, it follows from Corollary~\ref{cor:ac-infinite} that Corollary~\ref{cor:variation} extends to infinite measures:

\begin{corollary}\label{cor:pos}
Let $\mu \in \M(G)$.  Then $\mu \in \RM(G)$ if and only if $|\mu| \in \RM(G)$.
\end{corollary}

\begin{proof}
This follows from the definitions, Corollary~\ref{cor:variation}, and the observation that, for any $\varphi \in \Cc(G)$, we have  $\varphi |\mu| \ll |\varphi \mu| \ll \varphi |\mu|$.
\end{proof}

Next, we introduce the following definition for convenience.

\begin{definition}\label{def:nonvanishing}
    Let $X\subseteq G$, and let $\cA$ be a family of functions on $X$.  We say that~$\cA$ is \emph{not simultaneously vanishing on $X$} if for every $x \in X$, there exists an~${f \in \cA}$ such that $f(x) \neq 0$. 
\end{definition}

\begin{lemma}\label{lem:countable-nonvanishing}
    Let $\cA$ be a family of continuous functions on $G$.  If $K\subseteq G$ is compact and $\cA$ is not simultaneously vanishing on $K$, then there exists a finite set~$\cF\subseteq \cA$ such that $\cF$ is not simultaneously vanishing on $K$.  

    In particular, if 
    $G$ is $\sigma$-compact and $\cA$ is not simultaneously vanishing on $G$, then there exists a countable set $\cB \subseteq \cA$ such that $\cB$ is not simultaneously vanishing on $G$.
\end{lemma}

\begin{proof}
    To show the first claim, let $K$ be compact and assume that $\cA$ is not simultaneously vanishing on $K$.  Then for each $x\in K$, there exists an $f_x\in \cA$ such that~${f_x(x) \neq 0}$. By assumption, each $f_x$ is continuous on $G$, so there exists an open neighbourhood $U_x$ of $x$ such that $f_x(y) \neq 0$ for all $y \in U_x$.  Since $\{U_x \,:\, x\in K\}$ is an open cover of $K$, there must exist a finite set of points $x_1, x_2, \dots, x_N\in K$ such that $K \subseteq \bigcup_{i=1}^N U_{x_i}$, by the assumption that $K$ is compact. This means that the set $\cF = \{f_{x_1}, f_{x_2}, \dots, f_{x_N}\}$ is not simultaneously vanishing on $K$. 

    The second claim is obvious.
\end{proof}

\begin{lemma}\label{lem:not-sim-van}
    Let $G$ be $\sigma$-compact and let $\mu\in\M(G)$.  If $\cA \subseteq \Cb(G)$ is not simultaneously vanishing on $G$ and $f \mu \in \frm(G)$ for all $f \in \cA$, then there exists a function $g \in \Cb(G)$ with $g > 0$ such that $g \mu \in \frm(G)$.
\end{lemma}
\begin{proof}
By Lemma~\ref{lem:countable-nonvanishing}, we can find a sequence $f_n \in \cA$ that is not simultaneously vanishing on $G$. 

Pick a positive sequence $c_n$ such that 
\[
    c_n \max(\| f_n \|_{\infty}, \ver f_n \mu \ver) < 2^{-n} \ts ,
\]
for all $n$ and define
$g_n:= \sum_{k=1}^n c_k |f_k|$. Then $g_n$ is Cauchy in $(\Cb(G), \|\cdot \, \|_\infty)$, so $g_n$ converges to some $g\in \Cb(G)$. By positivity of $c_n$ and $|f_n|$ we have $g \geq c_n|f_n|$ for each $n$.  Since $\cA$ is not simultaneously vanishing on $G$, we get that $g > 0$.

%Moreover $F_n$ is an is an increasing sequence of functions that converges pointwise to $f$. 

%Next, since 
%\[
%sum_n \|c_n f_n \|_{L^1(\mu)} 
%\]
%we get that $F_n$ is Cauchy and hence convergent in $L^1(\mu)$. Since $F_n$ is increasing and converges poinwise to $f$, it follows that $F_n \to f$ also in $L^1(\mu)$. In particular, $f \in L^1(\mu)$ which shows that $f \mu$ is a finite measure. 

%Next, the monotone convergence theorem then gives 
%\[
%|f\mu-F_n\mu|(G) = \int_{G} |f-F_n|(t) \dd |\mu|(t)= \int_{G} f-F_n(t) \dd |\mu|(t) \to \int_{G} 0 \dd |\mu|(t) =0 \ts . 
%\]

The choice of $c_n$ also ensures that $g \mu$ is a finite measure.  Indeed, by the monotone convergence theorem we have
\[
    \ver g \mu \ver = \lim_{n \rightarrow \infty} \int_G g_n \,\dd |\mu| = \lim_{n \rightarrow \infty} \sum_{k=1}^n c_k \ver f_k \mu \ver \leq \lim_{n \rightarrow \infty} \sum_{k=1}^n 2^{-k} < \infty \ts .
\]
Moreover, we have
\[
    \lim_{n\rightarrow \infty} \ver g \mu - g_n \mu \ver \leq \lim_{n\rightarrow \infty} \sum_{k=n+1}^\infty c_k \ver f_k \mu \ver \leq \lim_{n\rightarrow \infty} \sum_{k=n+1}^\infty 2^{-k} = 0 \ts .
\]
Recall that, by assumption, we have $f_n \mu \in \frm(G)$ for all $n$.  By Corollary~\ref{cor:variation}, we then also have $g_n \mu \in \frm(G)$ for all $n$, since $\frm(G)$ is closed under finite linear combinations.  

Finally,  by Proposition~\ref{prop:rm-Banach}, we get that $g \mu \in \frm(G)$.
\end{proof}

We can now prove that, for finite measures, our general definition of the Rajchman property coincides with the classical definition.

\begin{theorem}\label{thm:R-iff-RM}  Let $G$ be $\sigma$-compact.  Then the finite Rajchman measures as defined in Definition~\ref{def:rajchman} are exactly the measures which are finite and satisfy Definition~\ref{def:Rajchman-unbounded}, i.e.,
\[
    \RM(G) \cap \m(G) = \frm(G) \ts .
\]
\end{theorem}
\begin{proof}
    $(\subseteq)$: Assume that $\mu \in \RM(G) \cap \m(G)$.  
    Since $\Cc(G)$ is not simultaneously vanishing on $G$, by Lemma~\ref{lem:not-sim-van}, we can find a function $g \in \Cb(G)$ with $g>0$ such that $g \mu \in \frm(G)$.
    Set~$f=\frac{1}{g}$. Then $\mu = f(g\mu) \ll g\mu$.
    Since $g\mu \in \frm(G)$ and $\mu$ is finite, we have $\mu \in \frm(G)$ by Theorem~\ref{thm:ac}.

    $(\supseteq)$:
    Assume that $\mu \in \frm(G)$.  Then for any $\varphi \in \Cc(G)$, we have that $\varphi \mu \in \frm(G)$ by Theorem~\ref{thm:ac}, so $\mu \in \RM(G)$.  
\end{proof}

We conclude this section with the following theorem, which shows that we can replace $\Cc(G)$ in Definition~\ref{def:Rajchman-unbounded} by any family of functions $\cA \subseteq L^1(\mu) \cap \Cb(G)$ that is not simultaneously vanishing on $G$. This will be especially helpful in Section~\ref{sec:Rajchman-FT} when using the Fourier theory of measures to further characterize the Rajchman property.

\begin{theorem}\label{thm:not-sim-van}
    Let $G$ be $\sigma$-compact and let $\mu \in \M(G)$. If $\cA \subseteq L^1(\mu) \cap \Cb(G)$ is not simultaneously vanishing on $G$, then
    \[
    \mu \in \RM(G) \Longleftrightarrow f\mu \in \frm(G) \qquad \forall f \in \cA \ts .
    \]
\end{theorem}
\begin{proof}
If $\mu\in \RM(G)$ and $f\in \cA$, it follows from Corollary~\ref{cor:ac-infinite} that 
%\[\varphi \cdot (f \mu) = f\cdot (\varphi \mu) \in \frm(G) \qquad \forall \varphi \in \Cc(G)\ts ,\]
$f \mu \in \RM(G)$.  Then, since $f\in L^1(\mu)$, we have that $f\mu$ is finite, so $f\mu \in \frm(G)$ by Theorem~\ref{thm:R-iff-RM}.  
    
Conversely, assume that $f\mu \in \frm(G)$ for all $f \in \cA$. 
By Lemma~\ref{lem:not-sim-van}, 
there exists some $g\in \Cb(G)$ with $g>0$ such that $g\mu \in \frm(G)$. Then, by Theorem~\ref{thm:R-iff-RM}, we also have $g \mu \in \RM(G)$. Finally, since 
\[
\mu =\frac{1}{g} \cdot g \mu \ll g \mu \in \RM(G) \ts ,
\]
we get $\mu \in \RM(G)$ by Corollary~\ref{cor:ac-infinite}.
\end{proof}

\subsection{Rajchman measures and the Fourier transform}\label{sec:Rajchman-FT}

Next, we characterize when a Fourier transformable measure $\gamma$ is a Rajchman measure in terms of its Fourier transform $\hgamma$.  Similarly, we also characterize when $\hgamma$ is a Rajchman measure in terms of $\gamma$.
Note that for twice Fourier transformable measures, each of the two following lemmas can be obtained from the other.  We instead prove each result without this extra assumption. 

\begin{lemma}\label{lem:FT-RM-hgamma}
Let $G$ be metrizable.   If $\gamma \in \MT(G)$ and $\cA \subseteq \Kt(G)$ is such that the set $\{\hvarphi : \varphi \in \cA \}$ is not simultaneously vanishing on $\hG$, then the following are equivalent:
    \begin{enumerate}[label=(\roman*)]
        \item $\hgamma \in \RM(\hG)$;
         \item $\gamma*\varphi \in \Cz(G)$ for all $\varphi \in \Kt(G)$;
         \item $\gamma*\varphi \in \Cz(G)$ for all $\varphi \in \cA$.
     \end{enumerate}
     Moreover, if $\gamma \in \Minf(G)$, then (i)-(iii) are also equivalent to
     \begin{enumerate}[resume*]
         \item $\gamma \in \Mz(G)$.
     \end{enumerate} 
\end{lemma}
\begin{proof}
    (i) $\Rightarrow$ (ii): Assume that (i) holds.  By Corollary~\ref{cor:FT-conv}, we have that ${\hvarphi \, \hgamma \in \m(\hG)}$ and $\lt(\hgamma\,\hvarphi\rt)^{\pcheck} = \gamma * \varphi$.
    Moreover, we have that \hbox{${\hvarphi\,\hgamma\in \frm(\hG)}$} by Corollary~\ref{cor:ac-infinite} and Theorem~\ref{thm:R-iff-RM}, so $\gamma * \varphi \in \Cz(G)$. 

    (ii) $\Rightarrow$ (iii): This is immediate since $\cA \subseteq \Kt(G)$.

    (iii) $\Rightarrow$ (i): Assume that (iii) holds. This combined with Corollary~\ref{cor:FT-conv} gives us that ${(\hvarphi\,\hgamma)^{\pcheck} = \gamma * \varphi  \in \Cz(G)}$
    for all $\varphi\in \cA$.  Thus, we have that ${\hvarphi\,\hgamma \in \frm(\hG)}$ for all~${\varphi \in \cA}$, so $\hgamma \in \RM(\hG)$ by  Theorem~\ref{thm:not-sim-van}. 

    Lastly, assume that $\gamma$ is translation bounded.  Then (ii) $\Leftrightarrow$ (iv) by Lemma~\ref{lem:approx-id}.
\end{proof}

\begin{remark}\label{rem-1}
Statement (iv) in Lemma~\ref{lem:FT-RM-hgamma} implies that $\gamma$ is translation bounded by Proposition~\ref{prop:TB-Cu}.  
On the other hand, there exist Fourier transformable measures~$\gamma$ that are not translation bounded, yet still have $\hgamma \in \RM(\hG)$.  Indeed, the example described in Remark~\ref{rem:FT-not-TB} guarantees this.
\end{remark}

We now prove a similar set of results when $\gamma$ is a Rajchman measure.

% \begin{proposition}\label{prop:L1-conv-Cz}
%     If $f \in L^1(G)$ and $g \in \Cz(G)$, then $f*g \in \Cz(G)$.
% \end{proposition}

% \begin{proof}
%     Choose a sequence $f_n \in \Cc(G)$ such that $\|f_n - f \|_1 \rightarrow 0$.  Then
%     \[
%     \|f*g - f_n*g \|_\infty = \|(f_n - f)*g\|_\infty \leq \|f_n - f\|_1 \|g\|_\infty \rightarrow 0 \ts .
%     \]
%     so $f*g \in \Cz(G)$, as desired.
% \end{proof}

\begin{lemma}\label{lem:FT-RM-gamma}
    Let $G$ be $\sigma$-compact.  If $\gamma \in \MT(G)$ and $\cA \subseteq \Kt(G)$ is not simultaneously vanishing on $G$, then the following are equivalent:
    \begin{enumerate}[label=(\roman*)]
         \item $\gamma \in \RM(G)$;
         \item $\hgamma*\hvarphi \in \Cz(\hG)$ for all $\varphi \in \Kt(G)$;
         \item $\hgamma*\hvarphi \in \Cz(\hG)$ for all $\varphi \in \cA$;
         \item $\hgamma \in \Mz(\hG)$.
     \end{enumerate}
\end{lemma}
\begin{proof}
    (i) $\Rightarrow$ (ii): Let $\varphi \in \Kt(G)$. Then, since $\gamma$ is Fourier transformable, we have that $\hvarphi$ and $\hgamma$ are convolvable as measures and $\hgamma * \hvarphi = (\varphi \, \gamma)^\phat$ by Proposition~\ref{prop:FT-conv}. On the other hand, we have $\varphi \, \gamma \in \frm(G)$ by the definition of $\RM(G)$. It follows that~${\hgamma * \hvarphi = (\varphi \, \gamma)^\phat \in \Cz(\hG)}$.
    
    (ii) $\Rightarrow$ (iii):  This is immediate since $\cA \subseteq \Kt(G)$.

    (iii) $\Rightarrow$ (i):  Assume that (iii) holds and let $\varphi \in \cA$.  By (iii) and the Fourier transformability of $\gamma$ we have $(\varphi \, \gamma)^\phat = \hgamma * \hvarphi \in \Cz(\hG)$, so $\varphi \, \gamma \in \frm(G)$. We then obtain that $\gamma \in \RM(G)$ by Theorem~\ref{thm:not-sim-van}.

    (ii) $\Rightarrow$ (iv):  Assume that (ii) holds. We aim to show that $\hgamma * \psi \in \Cz(\hG)$ for all~$\psi \in \Cc(\hG)$.  To this end, let $\psi \in \Cc(\hG)$ and let $\eps > 0$.  Since $\hgamma$ is the Fourier transform of a measure, we have that $\hgamma$ is translation bounded, so $\hgamma * \psi \in \Cu(\hG)$ by Proposition~\ref{prop:TB-Cu}. Thus, we can find some $\phi \in \Cc(\hG)$ such that 
    \[
    \|\hgamma * \psi - \hgamma * \psi * \phi \|_\infty < \frac{\eps}{2} \ts .
    \]
    Moreover, the set $\{\hvarphi \,:\, \varphi \in \Kt(G)\}$ is dense in $L^1(\hG)$ by Proposition~\ref{prop:MT-K2-dense}.  In particular, there exists some $\varphi \in \Kt(G)$ such that 
    \[
    \| \hvarphi - \phi \|_1 < \frac{\eps}{2 \|\hgamma * \psi \|_\infty + 1} \ts ,
    \]
    so that we obtain the following via the triangle inequality:
    \begin{align*}
         \|\hgamma * \psi - \hgamma * \psi * \hvarphi \|_\infty &\leq \|\hgamma * \psi - \hgamma * \psi * \phi \|_\infty + \|\hgamma * \psi * \phi - \hgamma * \psi * \hvarphi \|_\infty \\ 
         & < \frac{\eps}{2} + \|\hgamma * \psi \|_\infty \|\phi - \hvarphi \|_1 < \frac{\eps}{2} + \frac{\eps}{2} = \eps \ts .
    \end{align*}
    By (ii) we have $\hgamma * \hvarphi \in \Cz(\hG)$, so we also have  
    \[
    \hgamma * \psi * \hvarphi = \psi * (\hgamma * \hvarphi)\in \Cz(\hG)\ts .
    \]
    Since $\eps$ was arbitrary, this shows that $\hgamma * \psi \in \Cz(\hG)$, as desired.
    
    (iv) $\Rightarrow$ (ii): Assume that $\hgamma \in \Mz(\hG)$ and let $\varphi \in \Kt(G)$.  We aim to show that~$\hgamma * \hvarphi \in \Cz(\hG)$.  Let $\psi_\alpha \in \Cc(\hG)$ be an approximate identity for the 
    convolution in $\Cu(\hG)$, i.e., a net in $\Cc(\hG)$ such that 
    \[
    \|f*\psi_\alpha  - f\|_\infty \rightarrow 0 \ts ,
    \]
    for all $f \in \Cu(\hG)$. Since $\hgamma \in \Mz(\hG)$, we have $\hgamma * \psi_\alpha \in \Cz(\hG)$ for each $\alpha$.  We also have that $\hvarphi \in L^1(\hG)$ because $\varphi \in \Kt(G)$.  Therefore, we get\footnote{It is an easy exercise to show that if $G$ is any locally compact abelian group, we have~${f * g \in \Cz(G)}$ whenever $f \in \Cz(G)$ and $g \in L^1(G)$.  To see this, simply approximate $g$ by functions $g_n \in \Cc(G)$ so that $f*g$ may be expressed as the uniform limit of~$f*g_n$ in $\Cz(G)$.}
    \[
    (\hgamma * \hvarphi) * \psi_\alpha = (\hgamma * \psi_\alpha) * \hvarphi \in \Cz(\hG) \ts .
    \]  
    As $\psi_\alpha$ is an approximate identity for the convolution, we have  
    \[
        \|(\hgamma * \hvarphi) * \psi_\alpha - \hgamma * \hvarphi\|_\infty \rightarrow 0 \ts , 
    \]
    so $\hgamma * \hvarphi \in \Cz(\hG)$, as desired.
\end{proof}

\section{Nearly Rajchman measures}\label{sec:nearly_rajchman_measures}

In this section, we introduce the notion of nearly Rajchman measures.  We organize our results as we did for Rajchman measures in Section~\ref{sec:rajchman_measures}, beginning with the finite case, extending the definition to infinite measures, and then considering Fourier transformable measures.

We would like to define a nearly Rajchman measure to be any measure of the form~${\mu = c\delta_0 + \nu}$ where $\nu$ is a Rajchman measure.  Now, if the underlying group $G$ is discrete, then any measure (finite or infinite) on~$G$ is Rajchman due to compactness of $\hG$. Thus, we are only interested in nearly Rajchman measures on \emph{nondiscrete} groups.

First, we demonstrate the uniqueness of such a constant $c$ by showing we must have $c=0$ when $\mu$ is a Rajchman measure on a nondiscrete group.

\begin{lemma}\label{lem:R-not-pp}
    Let $\mu \in \RM(G)$.  If $G$ is nondiscrete, then $\mu(\{x\}) = 0$ for all $x \in G$.  In particular, we have $\mu(\{0\})=0$.  
\end{lemma}

\begin{proof} The case when $\mu \in \frm(G)$ holds by Corollary~\ref{cor:WAP_0}.

For an arbitrary Rajchman measure $\mu \in \RM(G)$, suppose by contradiction that there exists some $x\in G$ such that~${\mu(\{x\}) \neq 0}$.  Pick any $\varphi \in \Cc(G)$ such that~${\varphi(x) \neq 0}$.  Then $
    (\varphi \mu)(\{x\}) = \varphi(x) \mu(\{x\}) \neq 0$.
    However, we also have~${\varphi \mu \in \frm(G)}$ so~$(\varphi \mu)(\{x\}) = 0$, a contradiction.
\end{proof}

\subsection{Finite nearly Rajchman measures}

We are now ready to define the notion of finite nearly Rajchman measures. 

Throughout this section, \textbf{we assume that $G$ is nondiscrete}.

\begin{definition}\label{def:nearly-Rajchman} 
    We say that a measure $\mu \in \m(G)$ is a \emph{nearly Rajchman measure} if there exists some $\nu\in\frm(G)$ and $c \in \CC$ such that 
    \begin{equation}\label{eq:nr-def}
        \mu = c\delta_0 + \nu\ts ,
    \end{equation}
    and denote the space of all finite nearly Rajchman measures by $\nr(G)$.
\end{definition}

With this definition, it follows from Lemma~\ref{lem:R-not-pp} that $c = \mu(\{0\})$, and that both the constant~$c$ and the Rajchman measure~$\nu$ are unique.  In particular, we have
\[
\nr(G)= \CC\delta_0 \oplus \frm(G)  \ts ,
\]
and a finite measure $\mu$ is nearly Rajchman if and only if $\mu - \mu(\{0\})\delta_0 \in \frm(G)$.  Therefore, by Proposition~\ref{prop:rm-Banach}, we have the following.

\begin{proposition}
The space $(\nr(G), \ver \cdot \ver)$ is a Banach space.
\end{proposition}

Moreover, the constant $c$ in the definition of a finite nearly Rajchman measure agrees with the limit of the Fourier transform of the measure at infinity.

\begin{proposition}\label{prop:strongly-mixing}
    Let $\mu \in \m(G)$.  Then $\mu \in \nr(G)$ if and only if~$\lim_{\chi\rightarrow\infty} \hmu(\chi)$ exists.  Moreover, in this case, we have $\lim_{\chi\rightarrow\infty} \hmu(\chi) = \mu(\{0\})$.
\end{proposition}
\begin{proof}
$(\Rightarrow)$: Let $\mu = c \delta_0 +\nu$ for some $\nu \in \frm(G)$. Then $c = \mu(\{0\})$ and we have 
\[
\hmu(\chi)= c + \hnu(\chi) \ts ,
\]
for all $\chi \in \hG$. Since $\hnu \in \Cz(\hG)$, it follows that
$\lim_{\chi\rightarrow \infty} \hmu(\chi)$ exists and is equal to $c$.

$(\Leftarrow)$: 
Assume that $\lim_{\chi\rightarrow\infty} \hmu(\chi)$ exists and is equal to $c$.  Define $\nu:= \mu -c \delta_0$.
Then $\hnu(\chi) = \hmu(\chi) - c \in \Cz(\hG)$, so~$\nu \in \frm(G)$.  Lastly, since $\mu = c\delta_0 + \nu$, we have that $c = \mu(\{0\})$ and $\mu \in \nr(G)$. 
\end{proof}

Let us now show that Theorem~\ref{thm:ac} extends from finite Rajchman measures to finite nearly Rajchman measures.

\begin{proposition}\label{prop:ac-nrm}
     Let $\mu \in \m(G)$ and $\nu \in \nr(G)$.  If $\mu \ll \nu$, then
    $\mu \in \nr(G)$.  
\end{proposition}
\begin{proof}
Let $\nu \in \nr(G)$.  Then there exists a constant $c \in \CC$ and some $\omega \in \frm(G)$ such that 
$\nu=c\delta_0 + \omega$. 

 Let $\mu$ be a finite measure with  $\mu \ll \nu$. By the Radon--Nikodym theorem, there exists some $f \in L^1(\nu)$ such that $\mu = f\nu$.  Moreover, Lemma~\ref{lem:R-not-pp} gives us\footnote{As we said above, throughout this section we assume that $G$ is nondiscrete, which allows us to use this lemma; however, for this result, that assumption is not required.   In the discrete case, we have that $\nr(G)=\frm(G)=\m(G)$, which is trivially a band in itself.} $\omega(\{0\})=0$.  This implies that $\omega \perp \delta_0$ and
 \[
 |\nu|= |c \delta_0+\omega| =|c| \delta_0 + |\omega| \ts .
 \]
 This gives us that $L^1(\nu)= L^1(\delta_0) \cap L^1(\omega)$. In particular, we have $f \in L^1(\omega)$.  Now, by Theorem~\ref{thm:ac}, we have $f \omega \in \frm(G)$.

It follows that
    \[
   \mu= f\nu = f(0) c\delta_0 + 
   %\underbrace{
   f \omega
   %}_{\in \frm(G)} 
   \in \nr(G) \ts .
    \]
\end{proof}

\begin{remark}
Exactly as for finite Rajchman measures (see Remark~\ref{rem:perp}), we have that $\nr(G)$ is a projection band in $\m(G)$.
\end{remark}

We now have the following as consequences of Proposition~\ref{prop:ac-nrm}.

\begin{corollary}\label{cor:mu-nr-iff-|mu|-nr}
    Let $\mu \in \m(G)$.  Then $\mu \in \nr(G)$ if and only if $|\mu| \in \nr(G)$.
\end{corollary}

\subsection{Infinite nearly Rajchman measures}  

We now extend the definition of nearly Rajchman measures to infinite measures.  

Throughout this section, again \textbf{we assume that $G$ is nondiscrete}.

\begin{definition}\label{def:infinite-nearly-Rajchman}
    We say that a measure $\mu \in \M(G)$ is a \emph{nearly Rajchman measure} if there exists some $\nu\in\RM(G)$ and $c \in \CC$ such that 
    \[
    \mu = c\delta_0 + \nu \ts ,
    \]
    and denote the set of nearly Rajchman measures by $\NR(G)$.
\end{definition}

The following proposition is clear from the definitions.

\begin{proposition}\label{prop:NR-unique}
Let $\mu \in \M(G)$.  Then $\mu \in \NR(G)$ if and only if 
\[
    \varphi \mu \in \nr(G) \ts ,
\]
for all $\varphi \in \Cc(G)$.
\end{proposition}

Just like the finite case, this general definition of nearly Rajchman measures in terms of the space $\RM(G)$ still yields the same basic properties mentioned in the previous section.  Specifically, we still have that $c = \mu(\{0\})$, as well as uniqueness of both $c$ and $\nu$.  Hence, we have
\[
    \NR(G)= \CC \delta_0 \oplus \RM(G) \ts.
\]

\begin{proposition}\label{prop:nr-implies-NR}
Let $G$ be $\sigma$-compact. Then the finite nearly Rajchman measures as defined in Definition~\ref{def:nearly-Rajchman} are exactly the measures which are finite and satisfy Definition~\ref{def:infinite-nearly-Rajchman}, i.e., 
\[
\NR(G)  \cap \m(G) = \nr(G) \ts .
\]
\end{proposition}

\begin{proof}
This follows from the definitions and Theorem~\ref{thm:R-iff-RM}.
\end{proof}

The following is a trivial consequence of Propositions~\ref{prop:TV-K-norm} and~\ref{prop:NR-unique}:

\begin{corollary}
    Let $\mu_n \in \NR(G)$ for all $n\in \NN$ and let $\mu \in \M(G)$.  If $K\subseteq G$ is compact with nonempty interior, then
    \[
    \| \mu_n - \mu \|_K \rightarrow 0 \Rightarrow \mu \in \NR(G) \ts .
    \]
\end{corollary}

Proposition~\ref{prop:NR-unique} also allows us to extend Proposition~\ref{prop:ac-nrm} to infinite measures:

\begin{corollary}\label{cor:NR-RLL}
    Let $\mu \in \M(G)$ and $\nu \in \NR(G)$.  If $\mu \ll \nu$, then $\mu \in \NR(G)$.
\end{corollary}

Thus, we also have:

\begin{corollary}
Let $\mu \in \M(G)$.  Then 
\[
\mu \in \NR(G) \Longleftrightarrow |\mu| \in \NR(G) \ts .
\]
\end{corollary}

We conclude this section with the following observation, which follows trivially from the definitions and Theorem~\ref{thm:not-sim-van}.

\begin{proposition}
    Let $G$ be $\sigma$-compact and let $\mu \in \M(G)$.  If $\cA \subseteq L^1(\mu) \cap \Cb(G)$ is not simultaneously vanishing on $G$, then
    \[
    \mu \in \NR(G) \Longleftrightarrow f\mu \in \nr(G) \ts ,
    \]
    for all $f \in \cA$.
\end{proposition}

\subsection{Nearly Rajchman measures and the Fourier transform}\label{sec:nearly_rajchman_FT}

We now consider a Fourier transformable measure $\gamma$ as we did in Section~\ref{sec:Rajchman-FT}, this time from the perspective of nearly Rajchman measures.  

More specifically, we will characterize when $\gamma$ is a nearly Rajchman measure in terms of $\hgamma$, and when $\hgamma$ is a nearly Rajchman measure in terms of $\gamma$.  Moreover, in each case, we will deduce that the measure of translates of any sufficiently nice Borel set must be, at long ranges, proportional to the volume of that Borel set. 

As the notion of nearly Rajchman measures is only relevant for nondiscrete groups, each result will indicate whether $G$ or $\hG$ is assumed to be nondiscrete.

\begin{theorem}\label{thm:ft-nr}
    Let $G$ be noncompact and metrizable. If $\gamma \in \MT(G)$ and~${\cA \subseteq \Kt(G)}$ is such that $\{\hvarphi : \varphi \in \cA \}$ is not simultaneously vanishing on $\hG$, then the following are equivalent:
        \begin{enumerate}[label=(\roman*)]
             \item $\hgamma \in \NR(\hG)$;
     %         \item For all $\varphi \in \Cc(G)$ the following limit exists 
       %         \[
       %             \lim_{x \to \infty } \gamma*\varphi(x)  \ts ;
       %         \]
             \item For all $\varphi \in \Kt(G)$, the following limit exists 
                 \[
                    \lim_{x \to \infty } \gamma*\varphi(x)  \ts ;
                \]
             \item For all $\varphi \in \cA$, the following limit exists 
                \[
                    \lim_{x \to \infty } \gamma*\varphi(x)  \ts .
                \]
         \end{enumerate}
         In this case, the measure $\gamma$ satisfies the following: 
    \begin{equation}\label{eq:nr-limit-1}
     \lim_{x \to \infty } \gamma*\varphi(x)  = c \int_{G} \varphi(t) \dd t    \ts ,
    \end{equation}
    for all $\varphi \in \Kt(G)$,
    where $c=\hgamma(\{0\})$. 

    Furthermore, if $\gamma \in \Minf(G)$, then (i)-(iii) are also equivalent to:
    \begin{enumerate}[resume*]
        \item For all $\varphi \in \Cc(G)$, the following limit exists 
                 \[
                    \lim_{x \to \infty } \gamma*\varphi(x)  \ts .
                \]
    \end{enumerate}
    In this case, the equality \eqref{eq:nr-limit-1} holds for all $\varphi \in \Cc(G)$.
\end{theorem}

\begin{proof}
    By definition, (i) holds if and only if there exists some $c\in \CC$ such that 
    \begin{equation}\label{eq:hgamma-cdelta0-RM}
    \hgamma - c\delta_0 \in \RM(\hG)\ts .
    \end{equation}

    Observe that the measure $\mu = \gamma - c \theta_G$ is Fourier transformable with Fourier transform $\hmu = \hgamma - c\delta_0$.  By Lemma~\ref{lem:FT-RM-hgamma}, we have that \eqref{eq:hgamma-cdelta0-RM} is equivalent to each of the following:
    \begin{enumerate}[label=\arabic*.]
    \item $\mu*\varphi \in \Cz(G) \qquad \forall \varphi \in \Kt(G)$;
    \item $\mu*\varphi \in \Cz(G) \qquad \forall \varphi \in \cA$.
    \end{enumerate}
    By direct computation, we see that
    \[
    \mu*\varphi = \gamma*\varphi - c \int_{G} \,\varphi(t) \,\dd t \ts .
    \]
    Moreover, this convolution is continuous by Corollary~\ref{cor:FT-cont}(a).  Therefore, we have that~$\mu*\varphi \in \Cz(G)$
    if and only if  $\lim_{x\rightarrow \infty} \gamma*\varphi(x)$ exists and is equal to $c \int_{G} \,\varphi(t) \,\dd t$.  This shows the equivalence of (i)-(iii).  Moreover, it validates \eqref{eq:nr-limit-1} for $\varphi \in \Kt(G)$ in the case when these statements hold.

    Finally, assume that $\gamma$ is also translation bounded.  In this case, Lemma~\ref{lem:FT-RM-hgamma} also gives us that \eqref{eq:hgamma-cdelta0-RM} is equivalent to 
    \begin{enumerate}[resume*]
        \item $\mu \in \Mz(G)$.
    \end{enumerate}
    It follows from the definition of $\Mz(G)$ that this is equivalent to 
    \[
        \mu * \varphi \in \Cz(G) \qquad \forall \varphi \in \Cc(G)\,.
    \]
    Moreover, the convolution $\mu *\varphi$ is always continuous by Proposition~\ref{prop:TB-Cu}, showing that 
    (iv) is also equivalent to (i)-(iii), and that \eqref{eq:nr-limit-1} is valid for any $\varphi\in\Cc(G)$ when these statements hold.
    This completes the proof.
\end{proof}

\begin{remark}
    If $\gamma$ satisfies statement (iv) in Theorem~\ref{thm:ft-nr}, then $\gamma$ must be translation bounded by Proposition~\ref{prop:TB-Cu}. On the other hand, Remark~\ref{rem:FT-not-TB} guarantees the existence of measures that satisfy Theorem~\ref{thm:ft-nr}~(i)-(iii) but which are not translation bounded.
\end{remark}

\begin{remark}
The constant $c = \hgamma(\{0\})$ in Theorem~\ref{thm:ft-nr} can be expressed in terms of any van Hove sequence.  Indeed, if $\gamma \in \MinfT(G)$, then 
    \[
    \hgamma(\{0\})  = \lim_{n\rightarrow \infty} \frac{\gamma(A_n)}{\vol(A_n)} \ts .
    \]
for any van Hove sequence~${(A_n)_{n\in\NN}}$. This is shown in \cite[Thm.~4.10.14]{MS2017}.
\end{remark}

\begin{theorem}\label{thm:gamma-nr}
Let $G$ be nondiscrete and $\sigma$-compact. If $\gamma \in \MT(G)$ and~${\cA \subseteq \Kt(G)}$ is not simultaneously vanishing on $G$,  then the following are equivalent:
    \begin{enumerate}[label=(\roman*)]
         \item $\gamma \in \NR(G)$;
         \item For all $\varphi \in \Kt(G)$,the following limit exists 
             \[
                \lim_{\chi \to \infty } \hgamma*\hvarphi(\chi)  \ts ;
            \]
         \item For all $\varphi \in \cA$, the following limit exists 
            \[
                \lim_{\chi \to \infty } \hgamma*\hvarphi(\chi)  \ts ;
            \]
        \item For all $\psi \in \Cc(\hG)$ the following limit exists 
            \[
                \lim_{\chi \to \infty } \hgamma*\psi(\chi)  \ts .
            \]
     \end{enumerate}
     In this case, the measure $\gamma$ satisfies the following: 
    \begin{equation}\label{eq-nr-2}
     \lim_{\chi \to \infty } \hgamma*\hvarphi(\chi)  = c \varphi(0) \qquad \forall \varphi \in \Kt(G) \ts ,
    \end{equation}
    and 
    \[
    \lim_{\chi \to \infty } \hgamma*\psi(\chi)  = c \int_{\hG} \psi(\chi) \,\dd \chi \qquad \forall \psi \in \Cc(\hG) \ts ,
    \]
    where $c = \gamma(\{0\})$.
\end{theorem}

\begin{proof}
    By definition, (i) holds if and only if there exists some $c \in \CC$ such that  
\begin{equation}\label{eq:gamma-cdelta0-RM}
\gamma - c\delta_0 \in \RM(G)\ts .
\end{equation}
By Lemma~\ref{lem:FT-RM-gamma}, we have that \eqref{eq:gamma-cdelta0-RM} is equivalent to each of the following:
\begin{enumerate}[label=\arabic*.]
\item $(\gamma - c\delta_0)^\wedge*\hvarphi \in \Cz(\hG)$ for all $\varphi \in \Kt(G)$;
\item $(\gamma - c\delta_0)^\wedge*\hvarphi \in \Cz(\hG)$ for all $\varphi \in \cA$;
\item $(\gamma - c\delta_0)^\wedge \in \Mz(\hG)$.
\end{enumerate}
By direct computation, we see that
\[
(\gamma - c\delta_0)^\wedge*\hvarphi = \hgamma*\hvarphi - c \int_{\hG} \,\hvarphi(\chi) \,\dd \chi  = \hgamma * \hvarphi - c\ts \varphi(0)\ts .
\]
Moreover, this convolution is continuous by Corollary~\ref{cor:FT-cont}(b).  Therefore, we have
\[(\gamma - c\delta_0)^\wedge*\hvarphi \in \Cz(\hG)\ts ,\] 
if and only if  $\lim_{\chi\rightarrow \infty} \hgamma*\hvarphi(\chi)$ exists and is equal to $c\varphi(0)$. 
This proves the equivalence of (i), (ii), and (iii). 

By definition of $\Mz(\hG)$, we have also that $(\gamma - c\delta_0)^\wedge \in \Mz(\hG)$ if and only if
\[
(\gamma - c\delta_0)^\wedge*\psi \in \Cz(\hG) \ts ,
\]
for all $\psi \in \Cc(\hG)$.
By another direct computation, we get
\[
(\gamma - c\delta_0)^\wedge * \psi = \hgamma * \psi - c \int_{\hG} \psi(\chi) \,\dd \chi \ts .
\]
For $\psi \in \Cc(\hG)$, the convolution $(\gamma- c\delta_0)^\wedge*\psi$ is continuous by Proposition~\ref{prop:TB-Cu} as the Fourier transform of a measure is always translation bounded.  Therefore, we also have that 
\[(\gamma - c\delta_0)^\wedge*\psi \in \Cz(\hG)\ts ,\] 
if and only if  $\lim_{\chi\rightarrow \infty} \hgamma*\psi(\chi)$ exists and is equal to $c\int_{\hG} \psi(\chi) \,\dd \chi$.
This gives us the equivalence of (i) and (iv), completing the proof.
\end{proof}

\subsection{Measures with uniformly discrete support}\label{sec:measures_with_uniformly_discrete_support}

Let $U$ be an open neighbourhood of $0$. Recall that a set $\Lambda \subseteq G$ is called $U$-uniformly discrete if 
\[
(x + U) \cap (y + U) = \emptyset \ts ,
\]
whenever $x,y \in \Lambda$ and $x \neq y$. We say that $\Lambda$ is uniformly discrete if $\Lambda$ is $U$-uniformly discrete for some $U$.  Note that a uniformly discrete set is always locally finite.  

We say that a measure $\mu \in \M(G)$ has uniformly discrete support if~$\mu$ is concentrated on a uniformly discrete set $\Lambda \subseteq G$. 

We will now show that in the special case when $\gamma$ has uniformly discrete support, there is no distinction between the nearly Rajchman and the Rajchman property for~$\hgamma$.  Moreover, we find that this is equivalent to $\gamma$ satisfying the following definition introduced in  
\cite{SS2019}.

\begin{definition} Let $\mu=\sum_{x \in \Lambda} c_x \delta_x$
be a measure in $\M(G)$ with locally finite support $\Lambda \subseteq G$. We say that $\mu$ has \emph{coefficients vanishing at infinity} if, for all $\eps>0$, there exists a finite set $F_\eps \subseteq G$ such that $\left| c_x \right| < \eps$ for all $x \in \Lambda\backslash F_\eps$. 
\end{definition}  

\begin{proposition}\label{prop:unif-disc-supp-NR-FT} Let $G$ be nondiscrete, noncompact and metrizable. If~${\gamma \in \M^\infty_T(G)}$ has uniformly discrete support, then the following are equivalent:
\begin{itemize}
    \item [(i)] $\hgamma \in \NR(\hG)$;
    \item [(ii)] $\hgamma \in \RM(\hG)$;
    \item [(iii)] $\gamma \in \Mz(G)$;
    \item[(iv)] $\gamma$ has coefficients vanishing at infinity.
\end{itemize}
\end{proposition}

\begin{proof}
The equivalence (iii) $\Leftrightarrow$ (iv) was shown in \cite[Prop.~23]{SS2019}\footnote{Although it is assumed throughout \cite{SS2019} that $G$ is $\sigma$-compact, this assumption is not required for the result of Prop.~23 to hold, as can be seen by inspection of the proof.}. Since (ii) $\Rightarrow$ (i) is obvious and (ii) $\Leftrightarrow$ (iii) follows from Lemma~\ref{lem:FT-RM-hgamma}, it suffices to show (i) $\Rightarrow$ (ii). Before proceeding with the proof of (i) $\Rightarrow$ (ii), we first sketch the main idea.  

By Theorem~\ref{thm:ft-nr}, if we assume (i), then we know that $\lim_{x \rightarrow \infty} \gamma *\varphi(x)$ exists for all $\varphi \in \Cc(G)$.  By Lemma~\ref{lem:FT-RM-hgamma}, we aim to show that this limit is always zero.  

Let~$\Lambda$ be the uniformly discrete support of $\gamma$.  Let $U$ be such that $\Lambda$ is $U$-uniformly discrete. Since $G$ is nondiscrete, we may choose $\varphi \in \Cc(G)$ with support much smaller than $U$. The support of $\gamma * \varphi$ consists of copies of $\supp(\varphi)$ centered at each point of $\Lambda$.  

In the limit $x \rightarrow \infty$, we consider two cases for the behaviour of $\gamma*\varphi(x)$ outside some compact set $K_\eps$.   On one hand, if $y \notin \Lambda + U$, then we already have $\gamma*\varphi(y) = 0$, since~$y$ lies outside of the support of $\gamma * \varphi$.  On the other hand, when $y \in \Lambda + U$, there exists a different point~$z \in (\Lambda + U) \backslash (\Lambda + \supp(\varphi))$, since $\supp(\varphi)$ is strictly contained in $U$.  For this point $z$, we still have $\gamma*\varphi(z) = 0$. Combining these cases implies that the limit at infinity is zero.   

We now proceed with the formal proof, which becomes somewhat technical when one verifies the details. To this end, let $c=\hgamma (\{ 0\})$.  We aim to show that $c = 0$. By Theorem~\ref{thm:ft-nr}, we have
\begin{equation}\label{eq:i-implies-ii}
\lim_{x \to \infty } \gamma*\varphi(x)  = c \int_{G} \varphi(t) \, \dd t   \qquad \forall \varphi \in \Kt(G) \ts .
\end{equation}

Let $U \subseteq G$ be an open and precompact neighbourhood of $0$ for which the support of~$\gamma$ is $U$-uniformly discrete. Assume without loss of generality that $U = -U$. 

Since $G$ is nondiscrete, there exists an open neighbourhood $V$ of $0$ with the properties $V = -V$, $V-V \subseteq U$, and $U \backslash (V-V) \neq \emptyset$. % To see this, recall that a singleton set is never open in a nondiscrete group.  Pick $x \in U$.  Since $\{x\}$ is not open, there exists some $y \in U$ such that $x \neq y$.  Ne{}xt, because we assume that $G$ is Hausdorff, we have that \{x\} is closed.  Thus, $x \in U' \deq U \backslash \{y\}$ and $U'$ is open.  
% Now, the map $F: (x,y) \mapsto x-y$ is continuous, so there exists some $W \subsetq G \times G open such that (0,0) \in W \subseteq F^{-1}(U)$.  Hence, there exist open sets $V_1$, $V_2$ in $G$ such that $0 \in V_1 \cap V_2$, such that $V_1 \times V_2 \subseteq W$.  Pick $V = V_1 \cap V_2$.
Fix~${\varphi \in \Kt(G)}$ with support contained in $V$ and $\int_{G} \varphi(t) \, \dd t =1$.

Let $\eps >0$. By \eqref{eq:i-implies-ii}, there exists a compact set $K_\eps$ such that 
\[
\left| \gamma*\varphi(x) - c \right| < \eps \qquad \forall x \notin K_\eps \ts .
\]
Since $\hG$ is nondiscrete, we have that $G$ is noncompact (see, for example, \cite[Sec.~1.7.3]{Rud1996}).  Therefore, there exists some $y \in G \backslash (K_\eps + \overline{U}+\overline{U})$.
We now split the proof into two cases, using $\supp(\gamma)$ to denote the support of $\gamma$.

\emph{Case 1.} First, assume that $(y-V) \cap \supp(\gamma)= \emptyset$.  Then we have $\gamma*\varphi(y) = 0$.
Since we also have $y \in G \backslash (K_\eps + \overline{U} + \overline{U}) \subseteq G \backslash K_\eps$, we immediately get 
\[
|c| = \left| \gamma*\varphi(y) - c \right| < \eps \ts .
\]

\emph{Case 2.} Next, assume that $(y-V) \cap \supp(\gamma) \neq \emptyset$.
By construction, we have~${-V \subseteq U}$. Therefore, 
since $\gamma$ has $U$-uniformly discrete support, there must exist $z \in G$ such that $(y-V) \cap \supp(\gamma)= \{ z \}$.

Let $t \in z+ (U \backslash (V-V))$. In particular, we have $t \in z+U$.  Since $z \in y-V$, we get
\[
t \in y-V+U \subseteq y+\overline{U}+\overline{U} \ts . 
\]
Now, we have $y\notin K_\eps + \overline{U}+\overline{U}$ and $U = -U$.  Thus, we also have $t \notin K_\eps$ and
\[
\left| \gamma*\varphi(t) - c \right| < \eps \ts .
\]

We claim that $\gamma*\varphi(t)=0$. Suppose by contradiction that $\gamma*\varphi(t) \neq 0$. Since~$\gamma$ has uniformly discrete support, this means that there exists a $w \in \supp(\gamma)$ such that
\[
    \gamma(\{w\}) \varphi(t-w) \neq 0 \ts .
\]
Since $\supp(\varphi) \subseteq V$, we must have $t-w \in V$, so we also have $t \in w + V \subseteq w + U$.  Therefore, we get
\[
    t \in (w + U) \cap (z + U) \ts ,
\]
which implies that $w=z$ by $U$-uniform discreteness.  This, in turn, gives us
\[
t - z \in V \subseteq V - V \ts ,
\] which means that $t \in z + V - V$. 
However, we chose $t \in z+ (U \backslash (V-V))$, so this is a contradiction. Thus, we have $\gamma*\varphi(t)=0$ and $|c| = |\gamma * \varphi(t) - c| <\eps$.

% This implies that $t \in \supp(\gamma)+V$.  In particular, we get that $t \in \supp(\gamma)$.  However, we also have $t \in z+U$ and $z \in \supp(\gamma)$, it follows from $\supp(\gamma)$ being $U$-uniformly discrete   that $t = z$.  This contradicts $t \in z+U \backslash (V-V)$, and we therefore conclude that 

In both cases we found that $|c|<\eps$. As $\eps >0$ was arbitrary, it follows that $c=0$, completing the proof of (i) $\Longrightarrow$ (ii).

% The following proof was redundant

% (ii) $\Rightarrow$ (iii): Let $U\subseteq G$ be an open set for which the support of $\gamma$ is $U$-uniformly discrete.  Fix some $\varphi \in \Kt(G)$ with $\varphi(0)=1$ and $\supp(\varphi) \subseteq U$.

% Since $\supp(\varphi) \subseteq U$, it follows from \cite[Lem.~5.8.3]{Str2017} that
% \[
% |\varphi*\gamma|=|\varphi|*|\gamma| \ts .
% \]
% Next, denoting the support of $\gamma$ by $\Lambda$, we have
% \[
% \gamma=\sum_{x \in \Lambda} c_x \delta_x \ts .
% \]
% for some coefficients $c_x$.
% A short computation shows that, for all $x \in \Lambda$, we have 
% \[
% |\varphi*\gamma(x)|= |\varphi|*|\gamma|(x) =|c_x| \ts .
% \]

% Now, since $\gamma*\varphi$ is the inverse Fourier transform of the finite measure $\widehat{\varphi}\ts \widehat{\gamma}$, we have that $\gamma*\varphi \in \Cu(G)$. This implies that $\{ |c_x| : x \in \Lambda \}$ is bounded.  Since $\Lambda$ is uniformly discrete, it follows that $\gamma \in \cM^\infty(G)$.   

% Lastly, (iii) follows from this and Lemma~\ref{lem:FT-RM-hgamma}.
\end{proof}

\section{Positive measures and precompact sets at infinity}\label{sec:positive_measures}

In this section, we consider the limit identity
\begin{equation}\label{eq:nr-limit-2}
    \lim_{x\rightarrow \infty} \mu * \varphi (x) = c \int_G \varphi (t) \,\dd t \ts ,
\end{equation}
uncovered in Section~\ref{sec:nearly_rajchman_FT}.  More specifically, we consider positive measures which satisfy \eqref{eq:nr-limit-2} for all $\varphi \in \Kt(G)$, and show that this is equivalent to $\mu$ satisfying
\[
    \lim_{x\rightarrow \infty} \mu(x+W) = c\vol(W) \,, 
\]
for all precompact Borel sets $W$ with almost no boundary, i.e., with $\vol(\partial W) = 0$.  We will then consider the implications of this result for nearly Rajchman measures and the Fourier transform.  

We will often employ the following simple fact in the proofs to come.

\begin{lemma}
If $A, B \subseteq G$ are Borel sets with almost no boundary, then the sets~${A\cup B}$, $A \cap B$, and $A \backslash B$ also have almost no boundary. 
\end{lemma}

\begin{proof}
This follows from $\partial(A \cup B), \partial(A \cap B), \partial (A\backslash B) \subseteq (\partial A) \cup (\partial B)$.
\end{proof}

The next lemma achieves helpful bounds via regularity and Urysohn's lemma.

\begin{lemma}\label{lem:vol}
Let $\mu \in \Mpos(G)$.  If there exists some $c \geq 0$ such that \eqref{eq:nr-limit-2} holds for all $\varphi \in \Kt(G)$, then $\mu \in \Minf(G)$ and the following statements hold:
\begin{enumerate}[label=(\alph*)]
    \item The identity \eqref{eq:nr-limit-2} also holds for all $\varphi \in \Cc(G)$.
    \item For all compact sets $K \subseteq G$ we have 
    \[
    \limsup_{x \to \infty}  \mu(x+K) \leq c \vol(K) \ts .
    \]    
    \item For all open precompact sets $U \subseteq G$, we have 
    \[
    \liminf_{x \to \infty}  \mu(x+U)\geq c \vol(U) \ts .
    \]
\end{enumerate}
\end{lemma}

\begin{proof}
    It follows from Lemma~\ref{lem:pos-K2-TB} that $\mu$ is translation bounded.

    To prove (a), let $\varphi \in \Cc(G)$ be arbitrary and let $\eps > 0$. Since $\mu$ is translation bounded, we have $\mu*\varphi \in \Cu(G)$ by Proposition~\ref{prop:TB-Cu}.  
    Moreover, by an approximate identity argument, we can find some $\psi \in \Cc(G)$ such that 
    \[
    \| \mu*\varphi*\psi - \mu*\varphi \|_\infty <  \frac{\eps}{3} \ts ,
    \]
    and
    \[
    \left|\int_{G} \varphi*\psi(x) \,\dd x - \int_{G} \varphi(x) \,\dd x \right| <\frac{\eps}{3|c|+1} \ts .  
    \]
    Since $\varphi*\psi \in \Kt(G)$, it follows from \eqref{eq:nr-limit-2} that we can find a compact set $K$ such that 
    \[
    \left| \mu * \varphi*\psi (x) - c \int_G \varphi*\psi (t) \,\dd t \right| < \frac{\eps}{3} \ts .
    \]
   for all $x \notin K$.
    Then, we also get 
    \begin{align*}
      \left| \mu * \varphi (x) - c \int_G \varphi (t) \,\dd t \right|& \leq \left| \mu * \varphi (x)- \mu * \varphi*\psi (x) \right| + \\
      & \left| \mu * \varphi*\psi (x) - c \int_G \varphi*\psi (t) \,\dd t \right| + |c| \left|  \int_G \varphi*\psi (t) \,\dd t - \int_G \varphi(t) \,\dd t  \right| \\
      &< \frac{\eps}{3}+\frac{\eps}{3}+\frac{\eps}{3}=\eps \ts ,
    \end{align*}
    whenever $x \notin K$.
    This proves (a).

    To prove (b), let $K\subseteq G$ be compact and let $\eps > 0$.  Observe that for any $x \in G$ we have
    \[
    \mu (x+K) = \mu * 1_{-K}(x) \ts .
    \]
     By outer regularity of $\theta_G$, there exists an open set $U$ with $-K \subseteq U$ such that 
    \[
    \vol(U) \leq \vol(-K) + \eps = \vol(K) + \eps \ts .
    \]
    By Urysohn's lemma, there exists $\varphi \in \Cc(G)$ such that $1_{-K} \leq \varphi \leq 1_U$.  Since $\mu$ is positive, this gives us
    \[
    \mu * 1_{-K}(x) \leq \mu * \varphi(x)  \ts ,
    \]
    for all $x \in G$.
    By (a), we have that \eqref{eq:nr-limit-2} holds for $\varphi$.  This gives us the following:
    \begin{align*}
    \limsup_{x\rightarrow \infty} \mu(x+K) \leq \lim_{x\rightarrow \infty} \mu * \varphi(x) &= c \int_G \varphi(t) \,\dd t \leq c \vol(U) \leq c (\vol(K) + \eps) \ts .
    \end{align*}
    Taking $\eps \rightarrow 0$ proves (b).  
    
    The same method, this time using inner regularity, proves (c).
    % To prove (c), let $U\subseteq G$ be precompact and let $\eps > 0$.  Since $U$ is inner regular with respect to $\theta_G$, there exists a compact set $K \subseteq U$ such that
    % \[
    % \vol(K) \geq \vol(-U) - \eps = \vol(U) - \eps \ts .
    % \]
    % By Urysohn's lemma, there is a $\varphi \in \Cc(G)$ with $1_K \leq \varphi \leq 1_{-U}$, so we get
    % \[
    % \liminf_{x\rightarrow \infty} \mu(x+U) \geq \lim_{x\rightarrow \infty} \mu * \varphi(x) = c \int_G \varphi(t) \,\dd t \geq c \vol(K) \geq c (\vol(U) - \eps) \ts .
    % \]
    % Taking $\eps \rightarrow 0$ proves (c). 
\end{proof}

In what follows, we will combine the inequalities in Lemma~\ref{lem:vol} to obtain a similar equality for precompact Borel sets with almost no boundary.  In fact, we will show that the assumptions of Lemma~\ref{lem:vol} are \emph{equivalent} to this equality holding for all Borel sets of this type.  Our argument will rely on the following:

\begin{lemma}[{\cite[Lem.~3.6]{HR2015}}]\label{lem:almost-no-boundary}
    If $G$ is metrizable and $U$ is a neighbourhood of a compact set $K\subseteq G$, then there exists a neighbourhood $W$ of $K$ with $\vol(\partial W) = 0$ such that $K \subseteq W \subseteq U$.
\end{lemma}

\begin{corollary}\label{cor:almost-no-boundary}
       Let $G$ be metrizable. Then for any neighbourhood $U$ of $0$, there exists an open and precompact neighbourhood $W$ of $0$ with $\vol(\partial W) = 0$ and $W \subseteq U$. 
\end{corollary}

\begin{proof}
    By replacing $U$ by a smaller neighbourhood of $0$, we can assume without loss of generality that $U$ is precompact.
    Applying Lemma~\ref{lem:almost-no-boundary} with $K=\{0\}$
    gives the existence of a neighbourhood $W_0$ of $0$ with $\vol(\partial W_0) = 0$ and $W_0 \subseteq U$.  Finally, choosing $W = W_0^\circ$ gives an open set with the desired properties.
\end{proof}

We now apply Corollary~\ref{cor:almost-no-boundary} to prove the following theorem.

\begin{theorem}\label{thm-fct-borel}
    Let $G$ be metrizable and let $c  \geq 0$.  If $\mu \in \Mpos(G)$, then \eqref{eq:nr-limit-2} holds for all $\varphi \in \Kt(G)$, if and only if 
    \begin{equation}\label{eq:nr-vol}
        \lim_{x \to \infty}  \mu(x+W)= c \vol(W) \ts ,
    \end{equation}
    holds for every precompact Borel set $W \subseteq G$ with $\vol(\partial W) = 0$.  Moreover, in this case, we have $\mu \in \Minf(G)$, and \eqref{eq:nr-limit-2} holds for all $\varphi \in \Cc(G)$.
\end{theorem}

\begin{proof}
    $(\Rightarrow)$: Assume that $c \in \CC$ is such that \eqref{eq:nr-limit-2} holds for all $\varphi \in \Kt(G)$, and let $W \subseteq G$ be any precompact Borel set with $\vol(\partial W) = 0$.  By Lemma~\ref{lem:vol}, we have that~$\mu \in \Minf(G)$ and that \eqref{eq:nr-limit-2} holds for all $\varphi \in \Cc(G)$. 

    To show that \eqref{eq:nr-vol} holds, observe that Lemma~\ref{lem:vol} also gives us
    \[
     c \vol (W^\circ) \leq \liminf_{x \rightarrow \infty} \mu(x + W) \leq \limsup_{x\rightarrow \infty} \mu (x + W) \leq c \vol(\overline{W}) \ts .
    \]
    Since $\vol(\partial W) = 0$, we have $\vol(\overline{W}) = \vol(W^\circ) = \vol(W)$, so it follows that
    \[
         \liminf_{x \rightarrow \infty} \mu(x + W) = \limsup_{x\rightarrow \infty} \mu (x + W) = \lim_{x\rightarrow \infty} \mu (x + W) = c \vol(W) \ts ,
    \]
    as desired. 

    $(\Leftarrow)$:  Assume that \eqref{eq:nr-vol} holds for every precompact Borel set $W\subseteq G$ satisfying~$\vol(\partial W) = 0$.  It suffices to show that \eqref{eq:nr-limit-2} holds for any nonnegative $\varphi \in \Cc(G)$.  

    To this end, fix a compact neighbourhood $K \subseteq G$ of $0$. Let $\eps > 0$ and let~${\varphi \in \Cc(G)}$ be nonnegative.  Let $K$ be a compact set containing $\supp(\varphi) \cup \{0\}$.

    By uniform continuity of~$\varphi$, there exists an open neighbourhood $U$ of $0$ such that
    \begin{equation*}
    |\varphi(x) - \varphi(y)| < \eps \ts ,
    \end{equation*}
    whenever $x-y \in U$. Without loss of generality, we may assume that $U \subseteq K^\circ$.  By Corollary~\ref{cor:almost-no-boundary}, there exists an open and precompact neighbourhood $W$ of $0$ with~${\vol(\partial W) = 0}$ and $W \subseteq U \subseteq K^\circ$. 

    Since $K$ is compact, there exist finitely many points $\{t_i\}_{i=1}^m$ in $K$ such that 
    \[
    K \subseteq \bigcup_{i=1}^m \left(t_i + W\right) \ts .
    \]
    Define $W_1 = t_1 + W$ and take $W_i = (t_i + W) \backslash (W_1 \cup \dots \cup W_{i-1})$ for each $i = 2, \dots, m$.  Then $\{W_i\}_{i=1}^m$ are disjoint Borel sets, with almost no boundary, such that $K$ is contained in the union~$\bigcup_{i=1}^m W_i$. 
    Moreover, since $W_i \subseteq t_i + W \subseteq K + K$, we have that~${x-t_i} \in W \subseteq U$ for all $i$ and all $x \in W_i$, and
    \[
    \sum_{i=1}^m\vol(W_i)
    =\vol\left(\bigcup_{i=1}^m W_i\right)
    \leq \vol(K+K) \ts .
    \]

    With this setup, we now have
    \[
    \varphi(t_i) - \eps \leq \varphi (x) \leq \varphi(t_i) + \eps \qquad \forall x \in W_i \ts , 
    \]
    for all $i \in \{1, \dots , m\}$,
    and $\varphi = \sum_{i=1}^m \varphi \cdot 1_{W_i}$.  Combining these observations, we get
    \[
    \sum_{i=1}^m (\varphi(t_i) - \eps) 1_{W_i} \stackrel{(1)}{\leq} \varphi \stackrel{(2)}{\leq} \sum_{i=1}^m (\varphi(t_i) + \eps) 1_{W_i} \ts .
    \]
    By the inequality $(2)$ and \eqref{eq:nr-vol}, we have
    \begin{equation}\label{eq:almost-no-boundary-ineq1}
   \limsup_{x\rightarrow \infty} \mu*\varphi(x) \leq \lim_{x\rightarrow \infty}  \sum_{i=1}^m (\varphi(t_i) + \eps) \mu*1_{W_i}(x) = c \sum_{i=1}^m (\varphi(t_i) + \eps) \vol(W_i) \ts .
    \end{equation}
    On the other hand, the inequality $(1)$ gives us
    \begin{equation*}
        \sum_{i=1}^m (\varphi(t_i) - \eps) \int_G 1_{W_i}(t) \,\dd t =  \sum_{i=1}^m (\varphi(t_i) - \eps) \vol(W_i) \leq \int_G \varphi(t) \,\dd t\ts ,
    \end{equation*}
    which also implies that
    \begin{equation}\label{eq:almost-no-boundary-ineq2}
         \sum_{i=1}^m (\varphi(t_i) + \eps) \vol(W_i) \leq \int_G \varphi(t) \,\dd t + 2\eps\sum_{i=1}^m  \vol(W_i) \leq \int_G \varphi(t) \,\dd t + 2\eps\vol(K + K)\ts .
    \end{equation}
    Combining  \eqref{eq:almost-no-boundary-ineq1} with \eqref{eq:almost-no-boundary-ineq2} we get
    \[
    \limsup_{x\rightarrow \infty} \mu * \varphi (x) \leq c \int_G \varphi(t) \,\dd t + 2c\eps\vol(K + K) \ts . 
    \]
    Similarly, the inequality $(1)$ also gives us
    \begin{equation}\label{eq:almost-no-boundary-ineq3}
     \liminf_{x\rightarrow \infty} \mu*\varphi(x) \geq  c \sum_{i=1}^m (\varphi(t_i) - \eps) \vol(W_i) \ts ,
    \end{equation}
    and from the inequality $(2)$ we get
    \begin{equation}\label{eq:almost-no-boundary-ineq4}
    \sum_{i=1}^m (\varphi(t_i) - \eps) \vol(W_i) \geq \int_G \varphi(t) \,\dd t - 2\eps\vol(K + K)\ts .
    \end{equation}
    Combining  \eqref{eq:almost-no-boundary-ineq3} with \eqref{eq:almost-no-boundary-ineq4} we get
    \[
    \liminf_{x\rightarrow \infty} \mu * \varphi (x) \geq c \int_G \varphi(t) \,\dd t - 2c\eps\vol(K + K) \ts . 
    \]
    Putting it all together, we have shown that
    \begin{multline}
    c \int_G \varphi(t) \ts \dd t - 2c\eps\vol(K + K) \\ \leq \liminf_{x\rightarrow \infty} \mu * \varphi (x)   
    \leq \limsup_{x\rightarrow \infty} \mu * \varphi (x) \\ \leq c \int_G \varphi(t) \ts \dd t + 2c\eps\vol(K + K) \ts .
    \end{multline}
    Taking $\eps \rightarrow 0$, we get 
    \[
    \liminf_{x\rightarrow \infty} \mu * \varphi (x) = \limsup_{x\rightarrow \infty} \mu * \varphi (x) = \lim_{x\rightarrow \infty} \mu * \varphi(x) = c \int_G \varphi(t) \,\dd t \ts ,
    \]
    as desired.
\end{proof}

\begin{remark}
Under the assumptions of Theorem~\ref{thm-fct-borel}, one also has that \eqref{eq:nr-limit-2} holds for all $\varphi \in \Cc(G)$ if and only if \eqref{eq:nr-vol} holds for every precompact Borel set~$W$ with $\vol(\partial W) = 0$.  
\end{remark}

Combining Theorem~\ref{thm-fct-borel} with Theorem~\ref{thm:ft-nr}, we immediately get the following:

\begin{corollary}\label{cor:very-nice}
    Let $G$ be metrizable and noncompact.  Let $\gamma \in \MT(G) \cap \Mpos(G)$. Then $\hgamma \in \NR(\hG)$ if and only if there exists $c \geq 0$ such that
    \[
        \lim_{x\rightarrow \infty} \gamma(x + W) = c \vol(W) \,, 
    \]
    holds for every precompact Borel set $W \subseteq G$ with $\vol(\partial W) = 0$.  Moreover, in this case, we have $c = \hgamma(\{0\})$.
\end{corollary}

\begin{remark}
The assumption $\gamma \in \MT(G)\cap \Mpos(G)$ implies that $\gamma \in \Minf(G)$.  Indeed, any positive and Fourier transformable measure has a positive definite Fourier transform by \cite[Thm.~4.2]{AG1974}.  In particular, $\hgamma \in \MT(\hG)$, which implies that $\gamma \in \Minf(G)$ by \cite[Thm.~4.9.28]{BG2017}.
\end{remark}

Similarly, from Theorem~\ref{thm:gamma-nr} we also get the following:
\begin{corollary}\label{cor:nice}
    Let $G$ be nondiscrete and $\sigma$-compact. Let $\gamma \in \MT(G)$ and assume that $\hgamma \in \Mpos(\hG)$.  Then
    $\gamma \in \NR(G)$ if and only if there exists $c \geq 0$ such that
    \[
        \lim_{\chi \rightarrow \infty} \hgamma(\chi + W) = c\vol(W) \,, 
    \]
    holds for every precompact Borel set $W \subseteq \hG$ with $\vol(\partial W) = 0$.  Moreover, in this case, we have $c = \gamma(\{0\})$.
\end{corollary}

\begin{remark}
If $\mu \in \Minf(G)$, then Corollary~\ref{cor:nice} holds for the autocorrelation~$\gamma$ and the diffraction measure $\hgamma$ of $\mu$ (provided that~$G$ and $\hG$ satisfy the stated requirements) since the autocorrelation is always Fourier transformable and the diffraction is always positive. 
\end{remark}

\section{Measures with Nearly Rajchman Diffraction}\label{sec:nearly_rajchman_diffraction}

We now consider the nearly Rajchman property in the setting of diffraction.  Thus, throughout this section, \textbf{we assume that $G$ is second countable}.

We begin by combining Proposition~\ref{prop:double-conv} with our characterization of the property $\hgamma \in \NR(\hG)$ in Theorem~\ref{thm:ft-nr} to obtain the following.

\begin{theorem}\label{thm-diff-nr} 
    Assume that $G$ is noncompact.  Let ${\mu \in \Minf(G)}$.  If $\gamma$ is the autocorrelation of $\mu$ with respect to a van Hove sequence $(A_n)_{n\in\NN}$, then the following are equivalent:
    \begin{enumerate}[label = (\roman*)]
        \item $\hgamma \in \NR(\hG)$;
        \item For all $\varphi \in \Cc(G)$, the following limit exists:
        \[
            \lim_{x \to \infty } \lim_{n\rightarrow\infty} \frac{1}{\vol(A_n)} \int_{A_n} \mu*\varphi(x+y) \overline{\mu*\varphi(y)} \dd y \ts ;
        \]
        \item For all $\varphi, \psi \in \Cc(G)$, the following limit exists:
        \[
            \lim_{x \to \infty } \lim_{n\rightarrow\infty} \frac{1}{\vol(A_n)} \int_{A_n} \mu*\varphi(x+y) \overline{\mu*\psi(y)} \dd y \ts .
        \]
    \end{enumerate}
    In this case, for all $\varphi, \psi \in \Cc(G)$, we have
    \begin{equation}\label{eq:phi-psi-limit}
    \begin{split}
        \lim_{x \to \infty } \lim_{n\rightarrow\infty} \frac{1}{\vol(A_n)} \int_{A_n} &\mu*\varphi(x+y) \overline{\mu*\psi(y)} \dd y \\ 
        &= \widehat{\gamma}(\{0\}) \left(\int_{G} \varphi(t) \dd t\right) \overline{\left(\int_{G} \psi(t) \dd t\right)} \ts .
    \end{split}
    \end{equation}
\end{theorem}

\begin{proof}
Observe that, by Proposition~\ref{prop:double-conv}, we have
\[
\gamma*\varphi*\widetilde{\psi}(x)= \lim_{n\rightarrow\infty} \frac{1}{\vol(A_n)} \int_{A_n} \mu*\varphi(x+y) \overline{ \mu *\psi(y)} \dd y \ts .
\]
for all $\varphi, \psi \in \Cc(G)$, since $\gamma *\varphi*\widetilde{\psi}(x) = \gamma * T_{-x}\varphi * \widetilde{\psi}(0)$.
Moreover, we have
\[
    \Kt(G) =   \vspan \{ \phi*\psi : \phi, \psi \in \Cc(G) \} = \vspan \{ \varphi*\widetilde{\varphi} : \varphi \in \Cc(G) \} \ts ,
\] 
so the claim follows from Theorem~\ref{thm:ft-nr}, with a straightforward application of the convolution theorem yielding \eqref{eq:phi-psi-limit}:
\[
    \lim_{x\rightarrow \infty} \gamma * \varphi * \widetilde{\psi} (x) = c \int_G \varphi * \widetilde{\psi} (t) \,\dd t  = c \left(\int_{G} \varphi(t) \dd t\right) \overline{\left(\int_{G} \psi(t) \dd t\right)} \,,
\]  
where $c = \hgamma(\{0\})$.   %The lemma also gives that the value of the limit in \eqref{eq:phi-psi-limit} must be $c \int_G \varphi * \psi (t) \,\dd t$, which agrees with the desired result by a straightforward application of the convolution theorem.
\end{proof}

\begin{corollary}
Assume that $G$ is noncompact.  Let ${\mu \in \Minf(G)}$.  If $\gamma$ is the autocorrelation of $\mu$ with respect to a van Hove sequence $(A_n)_{n\in\NN}$, then the following are equivalent:
    \begin{enumerate}[label=(\roman*)]
        \item  $\hgamma \in \RM(\hG)$
        \item For all $\varphi \in \Cc(G)$, we have  
        \[
        \lim_{x \to \infty } \lim_{n\rightarrow\infty} \frac{1}{\vol(A_n)} \int_{A_n} \mu*\varphi(x+y) \overline{\mu*\varphi(y)} \dd y =0\ts .
        \]        
        \item For all $\varphi, \psi \in \Cc(G)$, we have  
        \[
        \lim_{x \to \infty } \lim_{n\rightarrow\infty} \frac{1}{\vol(A_n)} \int_{A_n} \mu*\varphi(x+y) \overline{\mu*\psi(y)} \dd y = 0 \ts .
        \]
    \end{enumerate}
\end{corollary}

% \begin{remark} 
% We consider the case of autocorrelation measures within the setting of dynamical systems in Appendix~\ref{sec:strongly_mixing_dynamical_systems}.  Under suitable assumptions, we find that the Fourier transform of the autocorrelation measure is nearly Rajchman when the dynamical system is strongly mixing (see Remark~\ref{rem-sm}).  However, since the dynamical spectrum can be significantly larger than the diffraction spectrum, we suspect that the converse may not hold.
% %Let $\mu$ be a translation bounded measure and let $\mm$ be an ergodic measure on $\XX(\mu)$. Let $\gamma_{\m}$ be the autocorrelation of the dynamical system and $\cA$ be a van Hove sequence along which the Bierkhoff ergodic theorem holds. By \cite[Thm.~5 and Prop.~6]{BL2004}, $\gamma_{\mm}$ is the autocorrelation with respect to $\cA$ of $\mm$-a.s. all $\omega \in \XX(\mu)$.
% % If $\mm$ is strong mixing, then, by Remark~\ref{rem-sm}, we have $\hgamma \in \NR(\hG)$.
% \end{remark}

\subsection{Autocorrelation of uniformly discrete point sets}

In the case of autocorrelation measures arising from uniformly discrete point sets, we can prove a stronger result. %Recall that ${\Lambda \subseteq G}$ is called a Delone set if $\Lambda$ is both uniformly discrete and relatively dense, where relatively dense means that that there exists a compact set $K\subseteq G$ such that~${\Lambda + K = G}$.  
Refer to Section~\ref{sec:measures_with_uniformly_discrete_support} for the definition of uniformly discrete. By an autocorrelation of $\Lambda$, we mean an autocorrelation of the Dirac comb $\delta_\Lambda \deq \sum_{x \in \Lambda} \delta_x$. 

Let us introduce some helpful notation.

\begin{definition} Let $\Lambda \subseteq G$ be a uniformly discrete point set. Given $\varphi \in \Cc(G)$ and a precompact Borel set $B \subseteq G$, we define the following notation:
\begin{enumerate}[label=(\alph*)]
\item $N_{\varphi}^\Lambda(x) \deq \delta_{\Lambda}*\varphi(x)= \sum_{y \in \Lambda} \varphi(x-y)$;
\item $N_{B}^\Lambda(x) \deq \delta_{\Lambda}*1_{B}(x)= \card(B \cap (x-\Lambda))$.
\end{enumerate}
\end{definition}

Using Theorem~\ref{thm-diff-nr} and the methods of Theorem~\ref{thm-fct-borel}, we get the following: 

\begin{theorem}\label{thm:ud-diffraction}
Assume that $G$ is noncompact. Let $U$ be an open neighbourhood of $0 \in G$. Let $\Lambda \subseteq G$ be $U$-uniformly discrete with~${\delta_\Lambda \in \Minf(G)}$. If $\gamma$ is the autocorrelation of $\Lambda$ with respect to a van Hove sequence $\cA = (A_n)_{n \in \NN}$, then the following are equivalent: 
\begin{enumerate}[label = (\roman*)]
    \item  $\hgamma \in \NR(\hG)$;
    \item For all $\varphi \in \Cc(G)$, the following limit exists: 
    \[
    \lim_{x \to \infty } \lim_{n\rightarrow\infty} \frac{1}{\vol(A_n)} \int_{A_n} N_{\varphi}^\Lambda(x+y) \overline{N_{\varphi}^\Lambda(y)} \dd y \ts ;
    \]
    \item For all $\varphi, \psi \in \Cc(G)$, the following limit exists: 
    \[
    \lim_{x \to \infty } \lim_{n\rightarrow\infty} \frac{1}{\vol(A_n)} \int_{A_n} N_{\varphi}^\Lambda(x+y) \overline{N_{\psi}^\Lambda(y)} \dd y \ts ;
    \]
    \item For all precompact Borel sets $B\subseteq G$ with almost no boundary, the following limit exists:
    \[
    \lim_{x \to \infty } \lim_{n\rightarrow\infty} \frac{1}{\vol(A_n)} \int_{A_n} N_{B}^\Lambda(x+y) N_{B}^\Lambda(y) \dd y \ts ;
    \] 
    \item For all precompact Borel sets $B,C \subseteq G$ with almost no boundary, the following limit exists:
    \[
    \lim_{x \to \infty } \lim_{n\rightarrow\infty} \frac{1}{\vol(A_n)} \int_{A_n} N_{B}^\Lambda(x+y) N_{C}^\Lambda(y) \dd y \ts ;
    \] 
    \item For all precompact Borel sets $B,C \subseteq G$ with almost no boundary, such that $B \subseteq t_1+U$ and $C \subseteq t_2+U$ for some $t_1,t_2 \in G$, the following limit exists:
    \[
    \lim_{x \to \infty } \lim_{n\rightarrow\infty} \frac{1}{\vol(A_n)} \int_{A_n} N_{B}^\Lambda(x+y) N_{C}^\Lambda(y) \dd y \ts .
    \] 
\end{enumerate}
In this case, for all $\varphi, \psi \in \Cc(G)$ and all precompact Borel sets $B,C \subseteq G$ with almost no boundary, we have
\begin{enumerate}[label=(\alph*)]
    %\item $\displaystyle \lim_{x \to \infty } \lim_{n\rightarrow\infty} \frac{1}{\vol(A_n)} \int_{A_n} N_{\varphi}^\Lambda(y) \overline{N_{\varphi}^\Lambda(y-x)} \dd y =c \left|\int_{G} \varphi(t) \dd t\right|^2$.
    \item $\displaystyle \lim_{x \to \infty } \lim_{n\rightarrow\infty} \frac{1}{\vol(A_n)} \int_{A_n} N_{\varphi}^\Lambda(x+y) \overline{N_{\psi}^\Lambda(y)} \dd y =c \left(\int_{G} \varphi(t) \dd t\right) \overline{\left(\int_{G} \psi(t) \dd t\right)}$,
    % \item For all Borel sets $B$ with almost no boundary we have 
    % \[
    % \lim_{x \to \infty } \lim_n \frac{1}{|A_n|} \int_{A_n} N_{B}^\Lambda(y) N_{B}^\Lambda(y-x) \dd y = c \left( \vol(B) \right)^2\ts ;
    % \] 
    \item $\displaystyle \lim_{x \to \infty } \lim_{n\rightarrow\infty} \frac{1}{\vol(A_n)}  \int_{A_n} N_{B}^\Lambda(x+y) N_{C}^\Lambda(y) \dd y = c  \vol(B) \vol(C)$,
    % \item If $B \subseteq t_1+U$ and $C \subseteq t_2+U$ for some $t_1,t_2 \in G$
    % \[
    % \lim_{x \to \infty } \lim_n \frac{1}{|A_n|} \int_{A_n} N_{B}^\Lambda(y) N_{C}^\Lambda(y-x) \dd y = c  \vol(B) \vol(C)\ts .
    % \] 
\end{enumerate}
where $c= \widehat{\gamma}(\{0\})$. 
\end{theorem}
\begin{proof}
    The equivalence (i) $\Longleftrightarrow$ (ii) $\Longleftrightarrow$ (iii), as well as the validity of equality (a) when these hold, follow from Theorem~\ref{thm-diff-nr} with $\mu = \delta_\Lambda$.

    The remaining equivalences and the equality (b) can be deduced in a way similar to the proofs of Lemma~\ref{lem:vol} and Theorem~\ref{thm-fct-borel}.  We will provide an outline here, skipping the technical steps that were previously demonstrated.

    To show (iii) $\Rightarrow$ (iv) and (iii) $\Longrightarrow$ (v), one can employ regularity of $\theta_G$ and Urysohn's lemma, as demonstrated in the proof of Lemma~\ref{lem:vol}.  We briefly outline the approach for (iii) $\Longrightarrow$ (v) here; the proof of (iii) $\Rightarrow$ (iv) is similar. Under the assumption (iii), one obtains 
    \begin{itemize}
        \item for all compact sets $K, K' \subseteq G$, we have
        \[
            \limsup_{x \to \infty } \lim_{n\rightarrow\infty} \frac{1}{\vol(A_n)}  \int_{A_n} N_{K}^\Lambda(x+y) N_{K'}^\Lambda(y) \dd y \leq c  \vol(K)\vol(K') \ts ;
        \]
        \item for all open precompact sets $U,V \subseteq G$, we have
         \[
            \liminf_{x \to \infty } \lim_{n\rightarrow\infty} \frac{1}{\vol(A_n)}  \int_{A_n} N_{U}^\Lambda(x+y) N_{V}^\Lambda(y) \dd y \geq c  \vol(U)\vol(V) \ts .
        \]
    \end{itemize}
    Applying the above inequalities with 
    $
    K = \overline{B} \ts, \  K' = \overline{C},  \ U = B^\circ \ts,  \ V = C^\circ \ts ,
    $
    as in the proof of Theorem~\ref{thm-fct-borel}, it follows that (v) and the equality (b) hold.

    To show (v) $\Longrightarrow$ (iii), one can again follow the same approach as in the proof of Theorem~\ref{thm-fct-borel}.  By linearity of the limits, the integral, and the convolution, it suffices to show that (iii) holds for nonnegative $\varphi, \psi \in \Cc(G)$. To this end, let $\varphi, \psi \in \Cc(G)$ be nonnegative and let $\eps > 0$.  By uniform continuity and Corollary~\ref{cor:almost-no-boundary}, there exists an open precompact neighbourhood $W$ of $0 \in G$ such that $\vol(\partial W) = 0$ and
    \[
        |\varphi(x) - \varphi(y)| < \eps \ts , \quad |\psi(x) - \psi(y)| < \eps \,,
    \]
    whenever $x - y \in W$.  Using the compact support of $\varphi, \psi$, we can find points $t_i$ such that $\supp(\varphi) \cup \supp(\psi) \subseteq \bigcup_{i=1}^m (t_i + W)$.  One can then construct precompact Borel sets $B_i$, $C_i$ with almost no boundary such that 
    \begin{equation}
        \sum_{i = 1}^m (\varphi(t_i) - \eps) 1_{B_i} \leq \varphi \leq \sum_{i = 1}^m (\varphi(t_i) + \eps) 1_{B_i} \ts,
    \end{equation}
    and
    \begin{equation}\label{eq:psi-Ci}
        \sum_{i = 1}^m (\psi(t_i) - \eps) 1_{C_i} \leq \psi \leq \sum_{i = 1}^m (\psi(t_i) + \eps) 1_{C_i} \ts.
    \end{equation}
    From here, a straightforward computation shows
    \begin{multline*}
        \limsup_{x \to \infty } \lim_{n\rightarrow\infty} \frac{1}{\vol(A_n)} \int_{A_n} N_{\varphi}^\Lambda(x+y) N_{\psi}^\Lambda(y) \dd y \\
        \leq \sum_{i,j = 1}^m (\varphi(t_i) + \eps)(\psi(t_j) + \eps) \lim_{x \to \infty } \lim_{n\rightarrow\infty} \frac{1}{\vol(A_n)} \int_{A_n} N_{B_i}^\Lambda(x+y) N_{C_j}^\Lambda(y) \dd y \ts ,
    \end{multline*}
    and
    \begin{multline*}
        \liminf_{x \to \infty } \lim_{n\rightarrow\infty} \frac{1}{\vol(A_n)} \int_{A_n} N_{\varphi}^\Lambda(x+y) N_{\psi}^\Lambda(y) \dd y \\
        \geq \sum_{i,j = 1}^m (\varphi(t_i) - \eps)(\psi(t_j) - \eps) \lim_{x \to \infty } \lim_{n\rightarrow\infty} \frac{1}{\vol(A_n)} \int_{A_n} N_{B_i}^\Lambda(x+y) N_{C_j}^\Lambda(y) \dd y \ts .
    \end{multline*}
    Taking $\eps \rightarrow 0$ proves the existence of the limit in (iii).  Moreover, by replacing $\psi$ by~$\varphi$ and $C_i$ by $B_i$ in \eqref{eq:psi-Ci}, we get (iv) $\Longrightarrow$ (ii).

    To show (vi) $\Longrightarrow$ (iv), let $B\subseteq G$ be a precompact Borel set with almost no boundary. By Corollary~\ref{cor:almost-no-boundary}, we may assume without loss of generality that $U$ has almost no boundary. By precompactness of $B$, there exist points $t_i$ such that~${B \subseteq \bigcup_{i=1}^m (t_i + U)}$.  Similar to the proof of Theorem~\ref{thm-fct-borel}, we use this to define a partition of~$B$ by taking $B_1 = B \cap (t_1 + U)$ and~${B_i = B \cap (t_i + U) \backslash (B_1 \cup \dots \cup B_{i-1})}$ for each~${i = 2, \dots, m}$. Then, each $B_i$ is a precompact Borel set with almost no boundary satisfying $B_i \subseteq t_i + U$ for all $i$, so the limit
    \[
        L_{i,j} \deq \lim_{x \rightarrow \infty} \lim_{n\rightarrow\infty} \frac{1}{\vol(A_n)} \int_{A_n} N_{B_i}^\Lambda(x+y) N_{B_j}^\Lambda(y) \dd y \ts ,
    \]
    exists for all $i, j \in \{1, \dots, m\}$.  Existence of the limit in (iv) follows.

    Since (v) $\Longrightarrow$ (iv) and (v) $\Longrightarrow$ (vi) are trivial, this completes the proof.  
\end{proof}

Let us recall here that for a point set $\Lambda \subseteq G$ such that 
\[
\lim_{n\rightarrow \infty} \frac{\card(\Lambda \cap (t+A_n))}{\vol(A_n)}  \ts ,
\]
exists uniformly in $t$, the diffraction $\hgamma$ of $\delta_\Lambda$ satisfies
$\widehat{\gamma}(\{0\}) = (\dens(\Lambda))^2$,
where 
\[
    \dens(\Lambda) \deq \lim_{n\rightarrow \infty} \frac{\card(\Lambda \cap A_n)}{\vol(A_n)}  \ts ,
\]
provided that $\cA = (A_n)_{n \in \NN}$ is a van Hove sequence with respect to which the autocorrelation $\gamma$ exists (see \cite[Thm.~3.5]{Str2022}). For point sets of this type, the value of $c$ in the limits (a) and (b) of Theorem~\ref{thm:ud-diffraction} can be replaced with $(\dens(\Lambda))^2$.  

Consider the case where $\Lambda$ is also $U$-uniformly discrete.  For a precompact Borel set $B\subseteq U$ with almost no boundary, observe that
\[
 N_{B}^\Lambda(y) = \sum_{t \in \Lambda} 1_{B}(y-t) \ts ,
\]
so $N_B^\Lambda(y) = 0$ unless there is at least one point of $\Lambda$ in $y - B$. Assume that the assumptions of Theorem~\ref{thm:ud-diffraction} hold and $\hgamma \in \NR(\hG)$. Then equality (b) gives us
\begin{equation*}
    \lim_{x \to \infty } \lim_{n\rightarrow\infty} \frac{1}{\vol(A_n)}  \int_{A_n} N_{B}^\Lambda(x+y) N_{B}^\Lambda(y) \dd y = (\dens(\Lambda)\vol(B))^2 \,.
\end{equation*}
We can interpret this result heuristically as follows.  Assume that the diffraction of $\Lambda$ is nearly Rajchman and that $x$ is sufficiently large. Then, the probability of finding points of $\Lambda$ in $x + y - B$ and $y-B$ simultaneously for a random position~$y$ sampled from a uniform distribution is roughly $(\dens(\Lambda)\vol(B))^2$.  Note also that the limit value $(\dens(\Lambda)\vol(B))^2$ is the same as the  probability of finding points of~$\Lambda$ in~${z - B}$ and~${y - B}$ simultaneously for two independent uniformly distributed positions $z$ and $y$.  %Alternatively, this can be interpreted as the probability of finding points of $\Lambda$ in both $y-B$ and $z-B$ for two random and independent positions~$y$ and~$z$.

\section{\texorpdfstring{Rotationally Invariant Measures in $\RR^d$}{Rotationally Invariant Measures in Rd}}\label{sec:nearly-rajchman-measures-in-Rd}

We now circle back to $\RR^d$ to prove that any measure which is rotationally invariant and radially concentrated is nearly Rajchman.  We begin with the case of finite measures.

\begin{lemma}\label{lem:Rd-Rajchman}
Let $d \geq 2$. If a measure $\mu \in \m(\RR^d)$ is rotationally invariant and radially concentrated, then $\mu \in \nr(\RR^d)$.
\end{lemma}

\begin{proof}
Let $\mu \in \m(\RR^d)$ be rotationally invariant and radially concentrated.  Then we can express $\mu$ in the form
\[
\mu=\sum_{r \in A} c_r \theta_r \ts ,
\]
for some countable set $A \subseteq [0,\infty)$, where $\sum_{r \in A} |c_r| < \infty$. To show that $\mu \in \nr(\RR^d)$, it suffices to verify that the finite measure
\[
    \nu \deq \mu - \mu(\{0\})\delta_0 = \sum_{r \in A'} c_r\theta_r \ts,
\]
is Rajchman, where $A' = A \backslash \{0\}$. 

Recall that

\begin{equation*}
\widehat{\ts \theta_{r}} (y)  = \Gamma \lt(\tfrac{d}{2}\rt)
    J_{\frac{d}{2}-1}\bigl( 2 \pi r \| y \| \bigr)
    \bigl( \pi r \| y \| \bigr)^{-\frac{d}{2} + 1} \ts .
\end{equation*}
One can easily deduce that~${\widehat{\ts \theta_r} \in \Cz(\RR^d)}$ using the standard series representations and asymptotic forms of the Bessel functions $J_\nu$.  Hence, we have $\theta_r \in \frm(\RR^d)$ for all $r \in A'$.  

% We also have the following upper bound \cite[Eq.~9.1.62]{AS1972}:
% \[
%     \sup_{t > 0} |J_{\nu}(t)| t^{-\nu} \leq \frac{1}{2^\nu \Gamma(\nu + 1)}  \ts,
% \]
% for any $\nu \geq -\frac{1}{2}$.  It follows that
% $\sup_{r \in A'} \|\widehat{\ts \theta_r}\|_\infty < \infty$.
%so the series 
%$\hnu(y) = \sum_{r \in A'} c_r \widehat{\ts \theta_r}(y)$
%is absolutely convergent for all $y\in \RR^d$.  
Next, let $r_i$ be such that~${A' = \{r_i\}_{i=1}^\infty}$ and define $\nu_N = \sum_{i = 1}^N c_{r_i} \theta_{r_i}$. Then
\[
    \ver \nu - \nu_N \ver  = \ver \sum_{i=N+1}^\infty c_{r_i}\theta_{r_i} \ver \leq \sum_{i=N+1}^\infty |c_{r_i}| \rightarrow 0 \ts ,
\]
so $\nu \in \frm(G)$ by Proposition~\ref{prop:rm-Banach}.
\end{proof}

This result is easy to extend to infinite measures.

\begin{proposition}\label{prop:Rajchman-Rd-1} Let $d \geq 2$. If a measure $\mu \in \M(\RR^d)$ is rotationally invariant and radially concentrated, then $\mu \in \NR(\RR^d)$.
\end{proposition}

\begin{proof}
Let $\mu \in \M(\RR^d)$ be rotationally invariant and radially concentrated.  Consider an arbitrary test function~${\varphi \in \Cc(\RR^d)}$.  Pick $R > 0$ such that $\supp(\varphi) \subseteq B_R(0)$, where~$B_R(0)\deq \{x \in \RR^d \,:\, \|x\| < R\}$ and define $\mu_R \deq \mu |_{B_R(0)}$  to be the restriction of $\mu$ to $B_R(0)$.  Then $\mu_R \in \nr(\RR^d)$ by Lemma~\ref{lem:Rd-Rajchman}.  By Proposition~\ref{prop:nr-implies-NR}, we also have $\mu_R \in \NR(\RR^d)$.  

Now, since $\varphi \mu = \varphi \mu_R \ll \mu_R$, it follows from Corollary~\ref{cor:NR-RLL} that $\varphi \mu \in \NR(\RR^d)$.  Since $\varphi \in \Cc(\RR^d)$ was arbitrary, this implies that $\mu \in \NR(\RR^d)$ by Proposition~\ref{prop:NR-unique}.
\end{proof}

\begin{remark}
More generally, using Theorem~\ref{thm:ac}, a similar proof shows that any measure $\mu \in \M(\RR^d)$ of the form
\[
    \mu = \sum_{r\in A} c_rf_r\theta_r \,,
\]
where $f_r \in \Lloc(\theta_r)$ and $A \subseteq [0,\infty)$ is countable, is nearly Rajchman. 
\end{remark}

Combining Proposition~\ref{prop:Rajchman-Rd-1} with Corollary~\ref{cor:RLL-infinite}, we get the following.

\begin{corollary}\label{cor:sc}
Let $\mu \in \M(\RR^d)$ be rotationally invariant for $d \geq 2$.  If $\mu$ is radially concentrated and $\nu \in \M(\RR^d)$ is absolutely continuous with respect to the Lebesgue measure on $\RR^d$, then $\mu + \nu \in \NR(\RR^d)$.  In particular, if $\mu \notin \NR(\RR^d)$, then~${(\mu_{\rd})_{\sc} \neq 0}$.
\end{corollary}

We conclude by pointing out that one can obtain asymptotics of finite measures of this type, provided that the radii of the spheres are not arbitrarily close to zero.

\begin{remark}
For finite measures, it is easy to show the following. Let $r_0>0$ and let $\mu$ be a finite measure of the form
\begin{equation}\label{eq:rot-form}
\mu=\sum_{r \in A} c_r \theta_r \ts ,
\end{equation}
for some countable set $A \subseteq [r_0,\infty)$. Then there exist constants $a, M > 0$ such that the Fourier transform of $\mu$ satisfies
\[
    |\hmu(y)| \leq M \|y\|^{-\frac{1}{2}} \ts,
\]
for all $\|y\| \geq a$.  The same asymptotics hold for the autocorrelation in order for the diffraction to have the form \eqref{eq:rot-form}.  
\end{remark}

\appendix

\section{A Nearly Rajchman View of Strongly Mixing Dynamics}\label{appendix}

The strongly mixing property of dynamical systems is of great interest in the theory of aperiodic order.  For an overview, see \cite[App.~B]{BG2013} and \cite[Ch.~2]{AA2020}.  The relationship between diffraction and Schr{\"o}dinger spectral measures is also an area of active discussion \cite[Sec.~5.3]{DS2026}. 

It is known that a nontrivial strongly mixing dynamical system on translation-bounded measures has continuous spectrum, which implies that system's invariant probability measure does not have pure-point diffraction (see \cite[Thm.~7]{BL2004}).  Moreover, it follows from the theory of Rajchman measures that every system with absolutely continuous spectrum is strongly mixing.  These results are discussed in \cite[Sec.~6.2]{RRS2024}. %\red{For the pinwheel tiling, the motivating example of this work, it remains unknown whether the associated dynamical system is strongly mixing. Add citation to Banff conference (Boris Solomyak?)} 

The nearly Rajchman property offers an alternate characterization of the strongly mixing property for ergodic dynamical systems. In what follows, we explore this while also recalling the well-known characterization via Rajchman measures.

For simplicity, we restrict our attention to topological dynamical systems; however, it is easy to extend the results to measurable systems.  Consider a continuous action 
\[
    \alpha: G \times X \rightarrow X \ts ,
\]
of $G$ on a compact space $X$.  Let $m$ be a $G$-invariant probability measure on $X$.  Then $\alpha$ induces the strongly continuous and unitary Koopman representation
\[
U: G \rightarrow \mathcal U (L^2(X,m)) \ts , \qquad U_t(f)(x) = f(\alpha(-t,x)) \ts .
\] 
We take the inner product on $L^2(X,m)$ to be linear in the first argument.  

\textbf{Assume that $G$ is noncompact,} and recall that the action $\alpha$ is strongly mixing if and only if 
\[
    \lim_{t \rightarrow \infty} \langle U_t f,g\rangle =\left(\int_X f\ts \dd m\right)\overline{\left(\int_X g\ts \dd m\right)}\ts ,
\]
holds for all $f, g \in L^2(X,m)$; compare \cite[Def.~2.10]{BM2000}.  Note that if $G$ were compact, the strongly mixing property would be trivially satisfied.  Moreover, when~$G$ is compact, the spectrum of $L^2(X,m)$ is pure point; see \cite[Sec.~2]{LS2009}.

Recall that, given any pair of functions $f, g \in L^2(X,m)$, there exists a finite measure $\rho_{f,g}$ on $\hG$, often called a \emph{spectral measure},  such that 
\[
    \langle U_t f, g \rangle  = \int_{\hG} \overline{\chi(t)} \ts \dd \rho_{f,g}(\chi) = \widehat{\rho_{f,g}} (t) \ts .
\]
Moreover, the spectral measure $\rho_f \deq \rho_{f,f}$ is positive for all $f \in L^2(X,m)$.

The unitary representation $U$ can also be uniquely characterized by a projection-valued measure $P$ on $\hG$ via
\[
    U_t = \int_{\hG} \overline{\chi(t)} \ts \dd P (\chi) \ts ,
\]
see \cite[Thm.~D.3.1]{BHV2008}. We also have that the spectral measures $\rho_{f,g}$ satisfy
\begin{equation}\label{eq:cross-spectral}
    \rho_{f,g}(B) \deq \langle P(B)f, g \rangle \ts ,
\end{equation}
on Borel sets $B \subseteq \hG$. 

In the following proposition, we show that such a system is strongly mixing if and only if the system is ergodic and all spectral measures are nearly Rajchman. We also note the standard equivalent characterizations in terms of Rajchman measures and the space of functions in $L^2(X,m)$ with trivial integral:
\[
    L^2_0(X, m) \deq \left\{f \in L^2(X, m) \,:\, \int_X f \ts \dd m = 0\right\} \ts .
\]

\begin{proposition}
Let $(X,m)$ be a probability space equipped with a measure-preserving action of $G$ on~$X$. Let $\rho_{f,g}$ be the cross-spectral measures as in \eqref{eq:cross-spectral}. Then the following are equivalent:
\begin{enumerate}[label=(\roman*)]
\item The system is strongly mixing;
\item The system is ergodic and $\rho_{f,g} \in \nr(\hG)$ for all $f,g \in L^2(X,m)$;
\item The system is ergodic and $\rho_{f} \in \nr(\hG)$ for all $f\in L^2(X,m)$;
\item $\rho_{f,g} \in \frm(\hG)$ for all $f \in L^2_0(X,m), g \in L^2(X,m)$;
\item $\rho_{f,g} \in \frm(\hG)$ for all $f,g \in L^2_0(X,m)$;
\item $\rho_{f} \in \frm(\hG)$ for all $f\in L^2_0(X,m)$.
\end{enumerate}
\end{proposition}

\begin{proof}

First, note that (i) $\Longrightarrow$ (vi), (ii) $\Longrightarrow$ (iii) and (iv) $\Longrightarrow$ (v) $\Longrightarrow$ (vi) are trivial.  Now, recall the following well-known inequality
\[
  |\rho_{f,g}(B)|^2  \leq \rho_f(B) \rho_g(B) \ts ,
\]
which holds for all Borel sets $B \subseteq \hG$; see, for example, \cite[p.~31]{DF2022}.  In particular, we have that $\rho_{f,g} \ll \rho_f$ and $\rho_{f,g} \ll \rho_g$.
From this, we get (iii) $\Longrightarrow$ (ii) and (vi)~$\Longrightarrow$~(iv) by Proposition~\ref{prop:ac-nrm} and Theorem~\ref{thm:ac}.  Therefore, to complete the proof, it suffices to show (ii) $\Longrightarrow$ (i) and (vi) $\Longrightarrow$ (iii). 
 
To see (ii) $\Longrightarrow$ (i), let $P$ be the projection-valued measure on $\hG$ associated with the unitary representation $U$.  Under the assumption (ii), it follows from Proposition~\ref{prop:strongly-mixing} that \[
    \lim_{t \rightarrow \infty} \langle U_t f, g \rangle  = \lim_{t \rightarrow \infty} \widehat{\rho_{f,g}}(t) = \rho_{f,g}(\{0\}) = \langle P(\{0\}) f, g \rangle \ts ,
\]  
for all $f,g \in L^2(X,m)$.  Next, since $P(\{0\})$ is the orthogonal projection onto the subspace of~${L^2(X,m)}$ fixed by $U$, we have that $P(\{0\})$ must be the projection onto the span of the constant functions by ergodicity; compare \cite[Thm.~2.1]{BM2000}.  This observation then gives us
\[
    \lim_{t \rightarrow \infty} \langle U_t f, g \rangle  =  \langle P(\{0\}) f, g \rangle = \left(\int_X f\ts \dd m\right)\overline{\left(\int_X g\ts \dd m\right)} \ts ,
\]
for all $f,g \in L^2(X,m)$, so the system is strongly mixing.

To see (vi) $\Longrightarrow$ (iii), let $f \in L^2(X,m)$ and define $c = \int_X f \ts \dd m$.  Then we can express $f$ as
\[
    f = f_0 + c \mathbf{1}\ts , 
\]
where $f_0\in L^2_0(X,m)$ and $\mathbf{1}$ is the constant function in $L^2(X,m)$ with value $1$.  
Then 
\[
    \rho_{f} =  \rho_{f_0 + c \mathbf{1}, f_0 + c \mathbf{1}} = \rho_{f_0} + \overline{c}\rho_{f_0,\mathbf{1}} + c\rho_{\mathbf{1}, f_0} + |c|^2\rho_{\mathbf{1},\mathbf{1}} \ts .
\]
It is easy to see that the middle two terms are zero and that $\rho_{\mathbf{1},\mathbf{1}} = \delta_0$,
where~$0$ denotes the identity in $\hG$.  Therefore, if statement (iv) holds, we get $\rho_{f_0} \in \frm(\hG)$ and $\rho_{f} \in \nr(\hG)$.  

To see that property (vi) implies ergodicity, suppose by contradiction that the system is not ergodic.  Then there exists an invariant function $f \in L_0^2(X,m)$ which is not almost everywhere constant.  Then
\[
    \lim_{t \rightarrow \infty} \widehat{\rho_f}(t) = \lim_{t \rightarrow \infty} \widehat{\rho_f}(t)  = \|f\|^2 > 0 \ts ,
\]
contradicting the assumption that $\rho_f$ is Rajchman.  

This completes the proof.
\end{proof}

\section*{Acknowledgements}

The author would like to extend her sincere gratitude to Nicolae Strungaru for suggesting this project, for his continuous support throughout the research process, and for contributing several ideas that led to the main results in this paper.  This research did not receive funding.

\section*{Statement on (Lack of) AI Usage}

Generative AI was not used in the research leading to this paper, and it was not used to generate any of the results or proofs in the manuscript.  ChatGPT was used only in the final stage for detecting minor corrections and typos needed to polish the manuscript.

\printbibliography

\end{document}